\documentclass[12pt]{article}
\usepackage[margin=1in]{geometry}
\usepackage{amsmath,amsthm,amssymb,amsfonts}
\usepackage{graphicx}
\usepackage{float} 
\usepackage{url}
\usepackage{xcolor}
\usepackage{tikz}
\usetikzlibrary{shapes.geometric,decorations.pathreplacing,arrows.meta}
\usepackage[colorlinks=true,linkcolor=blue!50!black,citecolor=blue!50!black,urlcolor=blue!50!black]{hyperref}
\hypersetup{pdftitle={Capturing the Invisible Spy},pdfauthor={Jamie Schmidt}}

\definecolor{spyred}{RGB}{204,65,65}
\definecolor{spyblue}{RGB}{170,198,228}
\definecolor{regA}{RGB}{252,228,200}
\definecolor{regB}{RGB}{214,230,246}
\tikzset{
  spy/.style={star, star points=5, star point ratio=2.3, fill=spyred, draw=none, minimum size=9pt, inner sep=0pt},
  wall/.style={line width=1.6pt, black},
  mote/.style={line width=1.6pt, black},
  guide/.style={gray!70, densely dotted, line width=0.5pt},
  spypath/.style={spyred, line width=0.9pt},
}
\newcommand{\dust}[5]{%
  \draw[gray!55, line width=0.4pt] (#1,#3) -- (#2,#3);
  \pgfmathsetmacro{\dustn}{int(floor((#2-#1)/#4-0.001))}%
  \foreach \k in {0,...,\dustn}{\draw[mote] ({#1+\k*#4},#3) -- ({min(#1+\k*#4+#5,#2)},#3);}%
}
\newcommand{\vdust}[5]{%
  \draw[gray!55, line width=0.4pt] (#1,#2) -- (#1,#3);
  \pgfmathsetmacro{\dustn}{int(floor((#3-#2)/#4-0.001))}%
  \foreach \k in {0,...,\dustn}{\draw[mote] (#1,{#3-\k*#4}) -- (#1,{max(#3-\k*#4-#5,#2)});}%
}

\newcommand{\R}{\mathbb{R}}

\theoremstyle{plain}
\newtheorem{theorem}{Theorem}
\newtheorem{lemma}[theorem]{Lemma}

\theoremstyle{definition}

\newtheorem{remark}[theorem]{Remark}

\begin{document}

\title{Capturing an Invisible Spy On the Plane}
\author{Jamie Schmidt}
\date{December 16, 2026}
\maketitle

\begin{abstract}
An invisible spy is attempting to evade capture in the plane. Suppose that he
may run at unit speed, and can be stopped only by a certain kind of wall that
can be built at rate~$\lambda$. What is the critical value $\lambda_C$
of this rate, above which the spy can be surrounded and contained (with
probability~$1$), and below which he will assuredly escape forever?

This problem, a variation on the one introduced by Bressan~\cite{bressan2007}
in 2007 and independently by Barghi and Winkler~\cite{BW} in 2013, replaces the
set of all paths of a given length (the blob) with a single, albeit secret,
path (the spy's journey).

Until now, no lower bound for $\lambda_C$
better than the trivial bound~$0$ has been known, and no upper bound for \(\lambda_C\) better than 2 has been published.

We show that $\lambda_C=1/2$, and that the spy cannot be contained at \(\lambda=\lambda_C\). 
\end{abstract}

\newpage
\section{Introduction}
\label{sec:intro}

\begin{figure}[H]
  \centering
  \begin{minipage}[t]{0.46\linewidth}
    \centering
    \includegraphics[width=\linewidth]{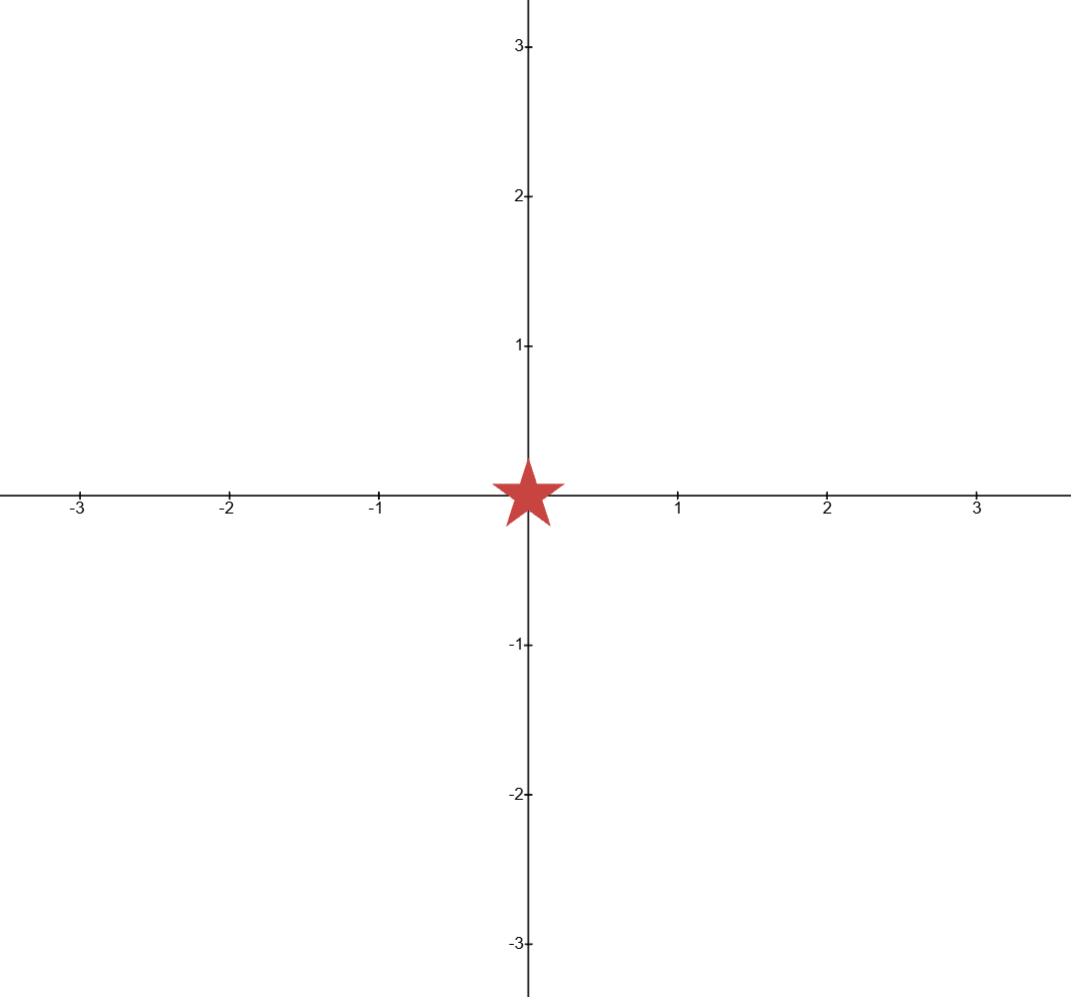}
    \caption{The spy at time $-1$.}
    \label{fig:spy-time-minus-one}
  \end{minipage}\hfill
  \begin{minipage}[t]{0.46\linewidth}
    \centering
    \includegraphics[width=\linewidth]{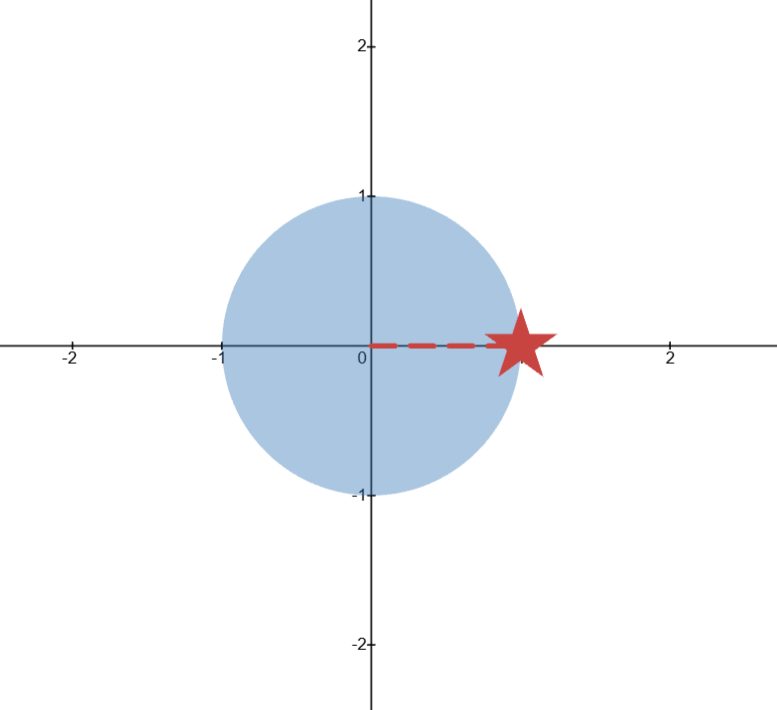}
    \caption{The spy at time $0$. The blue disk shows every point where the
      spy \emph{could} be.}
    \label{fig:spy-time-zero}
  \end{minipage}
\end{figure}

At time $t=-1$ the spy is at the origin (Figure~\ref{fig:spy-time-minus-one}).
He then moves secretly at unit speed, so that at time~$0$ he could be anywhere
in the unit disk (Figure~\ref{fig:spy-time-zero}).

\begin{figure}[H]
  \centering
  \includegraphics[width=0.5\linewidth]{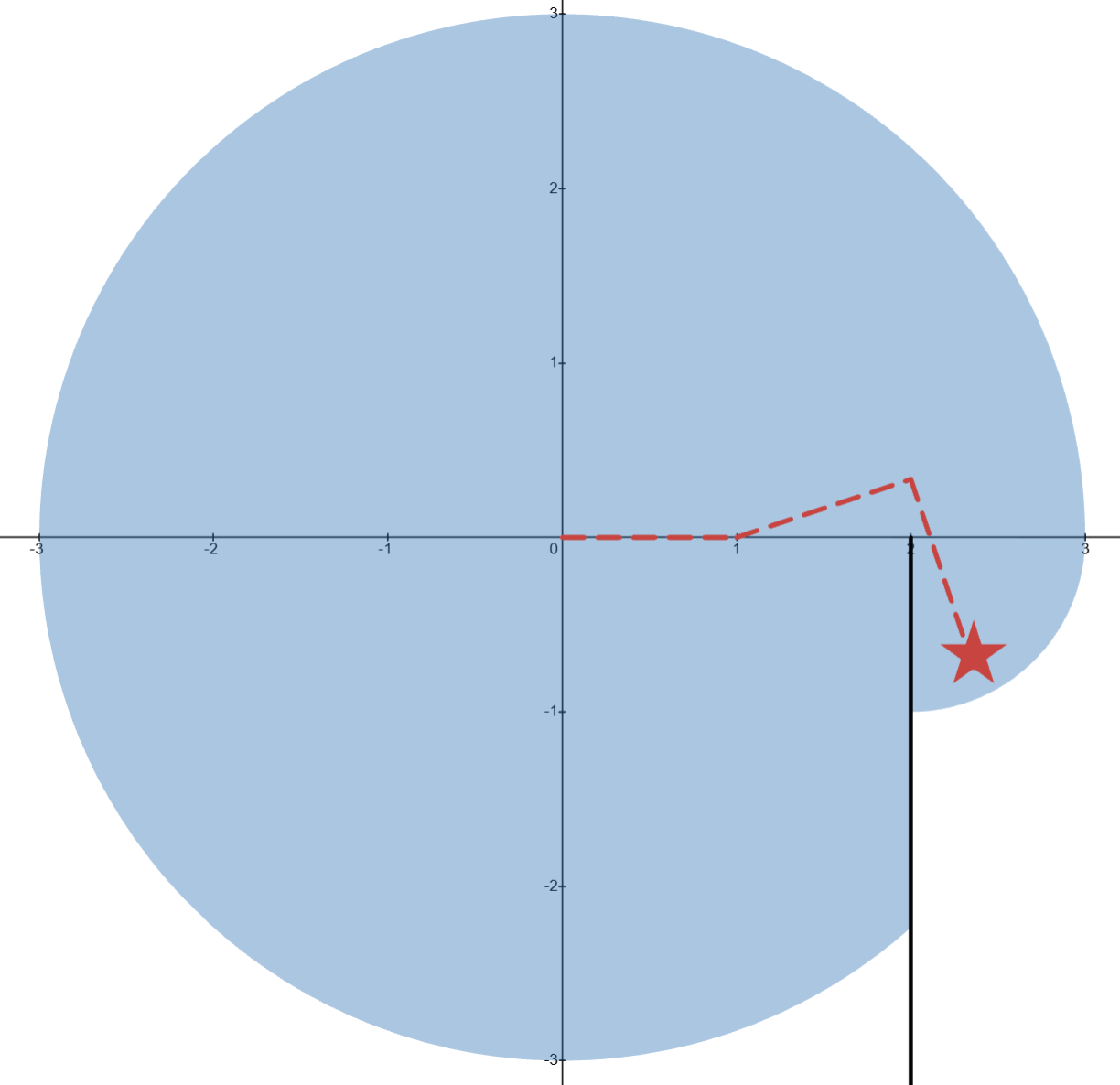}
  \caption{The spy at time $2$, with a wall drawn downward from $(2,0)$. The
    blue region shows every point where the spy could be.}
  \label{fig:spy-time-two}
\end{figure}

The spy cannot pass through a wall, but he can go around one
(Figure~\ref{fig:spy-time-two}).

Walls are finite unions of rectifiable compact curves, and at each time $t$ the
spy is a single point. We \emph{contain} the spy if, at some time $T$, he lies
in a bounded region enclosed by walls. Walls are built at rate at most
$\lambda$: for all times $0\le s<t$, the total length of wall built during the
interval $[s,t]$ is at most $\lambda(t-s)$. (A weaker, cumulative budget, under
which the total length of wall at time $t$ is merely at most $\lambda t$, would
let us save up wall and deploy it all at once. That trivializes the problem by Remark~\ref{rmk:saving}.) We are informed when we
have contained the spy.

The spy knows our strategy, and both strategies may be randomized (but, of course, we can assume the spy does not know which random decisions will be made). The spy also sees all drawn wall and may adjust accordingly. 

This is related to the fire-confinement problem, introduced by Bressan~\cite{bressan2007} and
studied further in~\cite{bressan2008,kleinlangetepelevcopoulos2015}; see also~\cite{bressanprize}. This gave the original upper bound of~$2$ for the spy, as it is also the current best upper bound for the fire-confinement problem.

\section{Preliminary reductions}
\label{sec:prelim}

We begin with a number of lemmas. 

\begin{lemma}[Resetting the board]
\label{lma:resetting}
A \emph{reset} is where we, as the wall-builder, remove all walls and place the spy within a distance
$\epsilon>0$ of the origin, effectively restarting the problem from the
beginning. Any strategy for building walls involving one or more resets can be converted into a strategy involving no resets that is at least as powerful.
\end{lemma}
\begin{proof}
Multiplying all distances and all times by the same constant factor leaves the
spy's speed $1$ and the building rate $\lambda$ unchanged, since one unit per
second is the same as $x$ units per $x$ seconds. Hence we may ``shrink'' the
plane by an arbitrary factor, bringing the spy (and all walls drawn so far) as
close to the origin as we like. This does not affect any strategy. 

And since walls only ever help us, we may then
delete them. 

Therefore, a reset can only hurt us, and any strategy involving one or more resets can be converted, by simply removing the resets, into a strategy with no resets that is at least as good.
\end{proof}

From now on, we will assume that we can reset at will, and that we will do so at time \(t=0\) to force the spy to start within \(\epsilon\) of the origin.

\begin{lemma}[Probabilistic capture]
\label{lma:prob-capture}
If, for some $\lambda$, there is a strategy that captures the spy in finite time
with probability at least $p>0$, then there is a strategy for the same
$\lambda$ that captures the spy with probability one.
\end{lemma}
\begin{proof}
Run the given strategy; it succeeds with probability at least $p$. If it fails,
apply Lemma~\ref{lma:resetting} to reset the game, so that the spy is within
distance $\epsilon=1$ of the origin, within the region he could occupy at
time~$0$ of the original game. We can therefore apply the given strategy again
and again, each time succeeding with probability at least~$p$. Hence, with
probability one, we eventually succeed.
\end{proof}

\begin{lemma}[Revelation]
\label{lma:revelation}
Suppose that at certain times an oracle gives us a point and assures us that it
is within distance $\eta>0$ of the spy; we call this a \emph{revelation}. If,
for some $\lambda$, there is a strategy that captures the spy in finite time
with probability at least $p>0$ after finitely many revelations, then there is a
strategy for the same $\lambda$ that captures the spy with probability one with
no revelations.
\end{lemma}
\begin{proof}
Consider the last revelation before the given strategy captures the spy. The
region the spy could occupy at that moment is bounded, and the spy lies in the
$\eta$-ball given by the revelation, so there is a probability, bounded below away from zero by
some $b>0$, that a guess of ours lies within $\eta$ of him. (For instance, if
we guess a uniformly random point of a disk of radius $R$ containing all his
possible positions, then $b\ge\eta^2/(4R^2)$, whatever he does.) Therefore, if
we merely assume that the spy is where our guess says he is, we capture him
with probability at least $q=pb>0$, which is again bounded below away from zero.

Inducing on the number of revelations: if $b_i>0$ is a lower bound on the
probability that our $i$th guess is within $\eta$ of the spy, then the strategy
that uses no revelations, and simply acts on guesses in place of all of them,
captures the spy with probability at least $p\prod_i b_i>0$. Therefore, by
Lemma~\ref{lma:prob-capture}, there is a strategy for the same $\lambda$ that
captures the spy with probability one with no revelations.
\end{proof}

It is important to note that, from the spy's perspective, there is no
difference between a revelation revealing a point within distance $\eta$ of him
and our simply guessing that point, since the wall-building strategy is the
same. Therefore, as long as our guess is accurate (within $\eta$ of the spy),
it is equivalent to having been told that point by a revelation. If the guess is
wrong, then acting as if it were accurate at worst fails to contain the spy, at
which point we apply Lemma~\ref{lma:resetting} and try again.

\begin{lemma}[Revelation-based strategies]
\label{lma:revelation-strategy}
Suppose that, for some $\lambda$, there is a strategy, which may use and adapt
to revelations, that captures the spy in finite time with probability at least
$p>0$, and that is guaranteed to have used only finitely many revelations
whenever it captures him. Then there is a strategy for the same $\lambda$ that
captures the spy with probability one with no revelations.
\end{lemma}
\begin{proof}
At the finite time at which the given strategy captures the spy with
probability $p$, it has used only finitely many revelations, so after the last of
them it has been running a strategy that captures the spy with probability at
least $p$. Therefore, by Lemma~\ref{lma:revelation}, there is a strategy for the
same $\lambda$ that captures the spy with probability one with no revelations.
\end{proof}

Combining the previous lemmas, the idea is to guess frequently where the spy is
and then to act with total confidence. If a guess is wrong, our strategy may
fail outright at no real cost, since we can reset; if every one of the finitely
many guesses is right, each having a probability bounded below  away from zero of being right,
then we contain the spy with probability bounded below  away from zero. The spy cannot adjust
his strategy to account for this, since with probability bounded below  away from zero the wall
builder's behavior is indistinguishable from one driven by true, oracular
revelations.

\begin{lemma}[The visible spy]
\label{lma:visible-spy}
If, for some $\lambda$, there is a strategy that captures the spy in finite
time with probability at least $p>0$ when we can always see where the spy is to
within distance $\eta>0$, then there is a strategy for the same $\lambda$ that
captures the spy with probability one with no revelations.
\end{lemma}
\begin{proof}
Let $t$ be the finite time by which the given strategy captures the spy with
probability~$p$. Instead of always seeing the spy to within $\eta$, expose him
every $\eta/2$ seconds with radius $\eta/2$. This uses $2t/\eta$ revelations, a
finite number, and since the spy cannot move more than $\eta/2$ in time
$\eta/2$, he is always within distance $\eta$ of the point given by the most
recent revelation. Hence the given strategy can be run using only these finitely
many revelations, and Lemma~\ref{lma:revelation-strategy} gives a strategy for the
same $\lambda$ that captures the spy with probability one with no revelations.
\end{proof}

This means we may always assume that we can see the spy up to an arbitrarily
small $\eta>0$, and the goal is merely to capture him in finite time with
probability bounded below away from zero. The converse is immediate: if we can capture the
invisible spy with probability one, then we can certainly capture him in finite
time with probability bounded below away from zero when we can see (almost) where he is, since
the probability of capture by time $T$ must be bounded below away from zero for some finite
$T$ for its limit as $T\to\infty$ to be one.

In Section~\ref{sec:upper} we describe a strategy against a spy who starts at
the origin and whose position we always know exactly. We then explain
(Remark~\ref{rmk:approx}) why it still works when we know his position only to
within a sufficiently small distance $\eta>0$, which by
Lemma~\ref{lma:visible-spy} is all we need.

\begin{remark}[Saving Wall is Trivial]
\label{rmk:saving}
If we allow wall to be saved up by only forcing the total length of wall at time \(t\) to be at most \(\lambda t\), then by Lemma~\ref{lma:visible-spy}, we can simply watch the spy move and do nothing for, say, \(\pi/\lambda\) seconds for any \(\lambda>0\), then place a unit circle around the spy to trap him. Therefore, if we allow wall to be saved up, we can contain the spy with probability 1 for any positive \(\lambda\).

It is currently unknown whether saving up wall allows capture of the spy with a lower \(\lambda\) in finite expected time (more on finite expected time in Section 5).
\end{remark}

\section{An upper bound: walls of dust}
\label{sec:upper}

Much of the work in this section was done independently by Doug Jungreis\cite{doug}, who contributed significantly to this upper bound work and has since found an alternative method of capturing the spy for \(\lambda=1/2+\epsilon\), which we outline at the end of this section.

We define \emph{$\delta$-dust with length $\ell$} along a directed curve $C$ of
length $L$ to be the result of the following process. First, divide $C$ into
$n=\lceil L/\delta\rceil$ segments $S_i$, each of length $s_i\le\delta$. Then
draw a length $s_i\ell/L$ of wall at the beginning of each $S_i$, in the
direction of $C$. 

\begin{figure}[H]
  \centering
  \includegraphics[trim={500 190 500 0}, clip, width=0.95\linewidth]{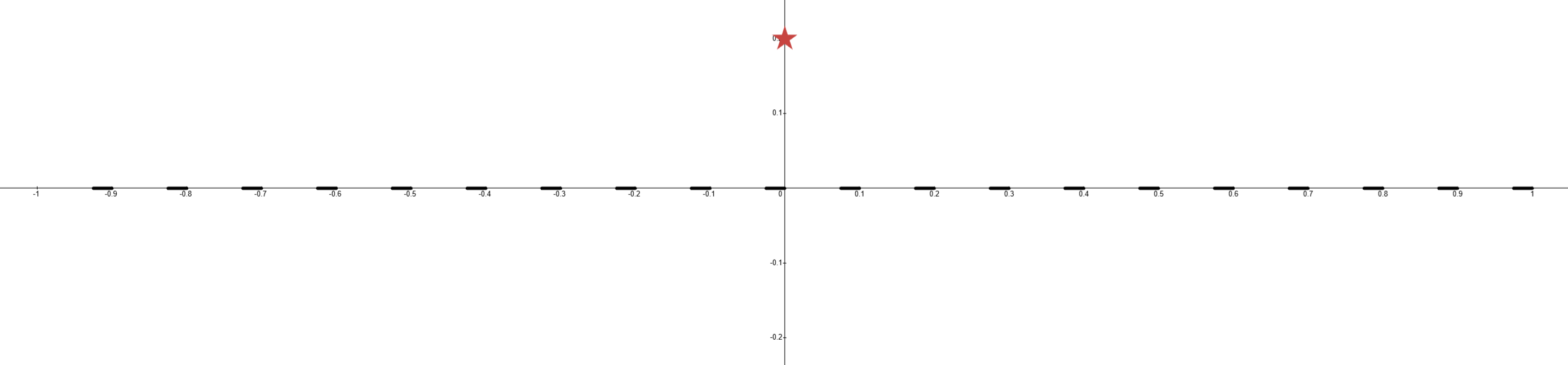}
  \caption{The spy sitting above a line of $0.1$-dust of length $0.5$ from $(1,0)$ to $(-1,0)$. Since the line is oriented from right to
    left, each segment of dust is filled in from the right.}
  \label{fig:dust}
\end{figure}

We call the walled portion of a segment of dust a \emph{mote}, and we call the
fraction $\ell/L$ of $C$ that is walled the \emph{completion} of the dust.

\begin{lemma}[Dust can keep up]
\label{lma:dust-keep-up}
If the spy runs along a curve carrying $\delta$-dust with length $\ell$ along a
directed curve $C$ of length $L$, then a rate $\frac{L-\ell}{L}$ suffices to
keep ahead of him, provided that he starts at the beginning of a mote of
dust and runs in the direction of $C$.
\end{lemma}
\begin{proof}
A mote of dust in a segment $S_i$ has length $s_i\ell/L$. The spy takes
time $s_i$ to run from one end of $S_i$ to the other, and this is the time we
have to fill in the entire segment. Since the length of wall we must create is
$s_i-s_i\ell/L=s_i\frac{L-\ell}{L}$, the required rate is
\[\frac{s_i\frac{L-\ell}{L}}{s_i}=\frac{L-\ell}{L}.\]
Since the spy starts at the beginning of the segment and runs to its end, he
can outpace the wall only if he runs further than the length of wall created
so far. After $t$ seconds (in which he runs a distance $t$), the total length
of wall in that segment is
\[t\,\frac{L-\ell}{L}+\frac{s_i\ell}{L}=\frac{tL+(s_i-t)\ell}{L}\ \ge\ \frac{tL}{L}=t,\]
as $0\le t\le s_i$. Hence the spy never outpaces the wall, and this rate
suffices to keep ahead of him.
\end{proof}

\begin{lemma}[Double-sided dust]
\label{lma:dust-double-sided}
If the spy runs in either direction along a curve carrying $\delta$-dust with length $\ell$ along a
directed curve $C$ of length $L$, where $L/\delta$ is an integer, then a rate
$\frac{L-\ell}{L}$ suffices to keep ahead of him, provided that he starts at
one end of a mote of dust and runs along it to the other end.
\end{lemma}
\begin{proof}
If the spy runs in the direction of $C$, then Lemma~\ref{lma:dust-keep-up}
applies immediately. So assume that he runs in the opposite direction. Since
$L/\delta$ is an integer, there are exactly $L/\delta$ segments of dust, and
since each has length at most $\delta$, each has length exactly $\delta$.
Therefore each segment contains a mote of length exactly $\ell\delta/L$. If
we reverse the orientation of $C$, the segments now end with a mote
instead of beginning with one. We can then shift the segments so that each
begins with a mote (except the first, which is irrelevant, since the spy
starts on a mote of dust and runs against the grain), and apply
Lemma~\ref{lma:dust-keep-up} again.
\end{proof}

\begin{lemma}[Any Wall In Dust Works]
\label{lma:dust-wall-built}
If the spy runs in either direction along a curve carrying $\delta$-dust with length $\ell$ along a
directed curve $C$ of length $L$, where $L/\delta$ is an integer, then a rate
$\frac{L-\ell}{L}$ suffices to keep ahead of him, provided that he runs along a length of wall (which may or may not be partially a mote of dust) of length \(\ell\delta/L\).
\end{lemma}
\begin{proof}
If the spy runs along a mote of dust, then by Lemma~\ref{lma:dust-double-sided}, a rate $\frac{L-\ell}{L}$ suffices to keep ahead of him. 

If he runs along a length of wall along \(C\) that is not a mote of dust, then the next non-walled section of \(C\) he would come across must be of length no more than \(\delta-\ell\delta/L\) before the next mote. We would have enough wall over that time to cover a length of \(\delta-\ell\delta/L\). Therefore, we can cover \(C\) in time until the next mote, at which point by Lemma~\ref{lma:dust-double-sided}, a rate $\frac{L-\ell}{L}$ suffices to keep ahead of him. 
\end{proof}

\begin{lemma}[We Can Always Get Small Enough]
\label{lma:dust-small-enough}
For any \(\gamma>0\), if the spy is a distance \(\epsilon>0\) from a curve carrying $\delta$-dust with length $\ell$ along a
directed curve $C$ of length $L$, where $L/\delta$ is an integer, there exists some \(\delta>0\) such that 
$\lambda=\frac{L-\ell}{L}(1+\gamma)$ suffices to keep ahead of him, provided that he runs directly to some point of \(C\) and then runs along it.
\end{lemma}
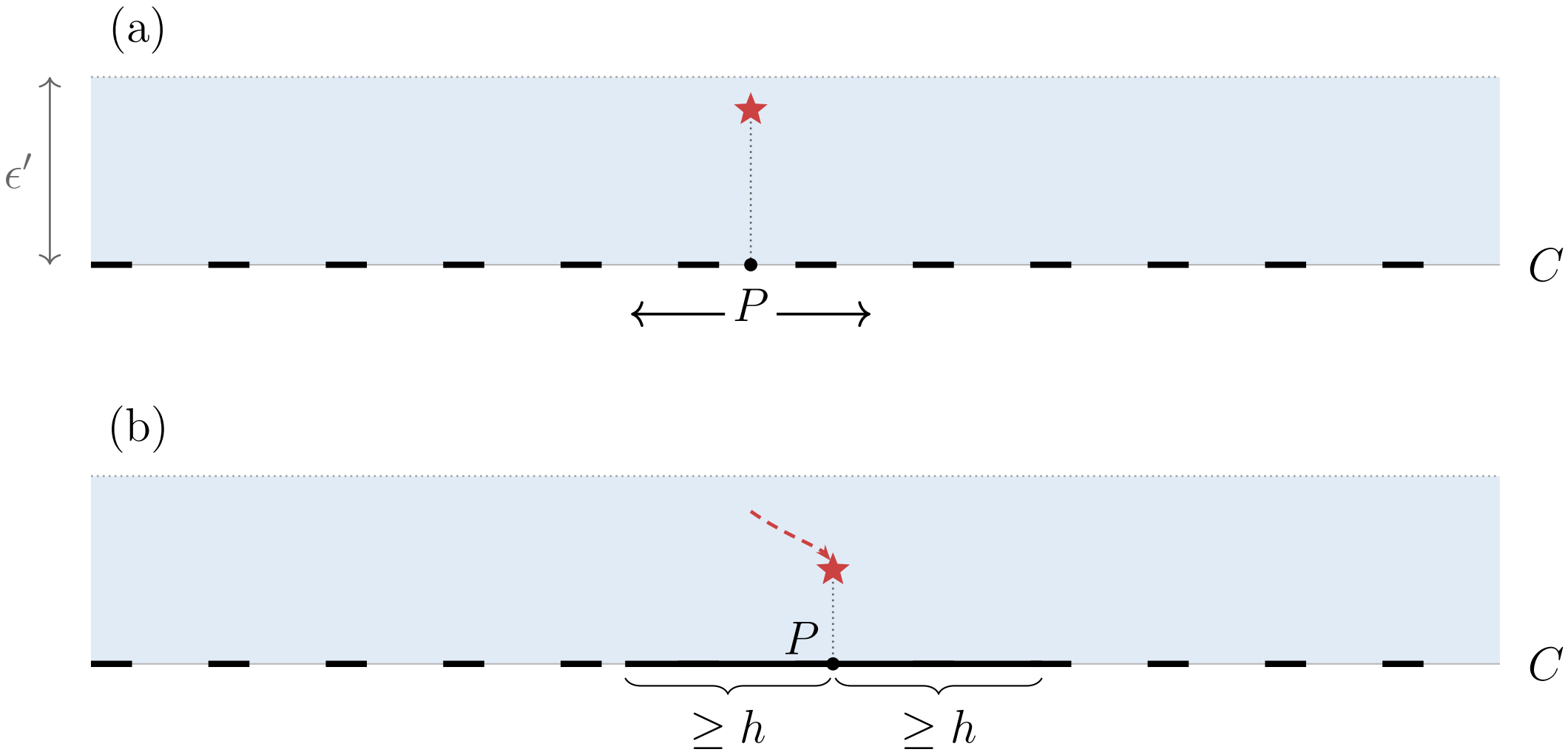
\begin{figure}[H]
  \centering
  \begin{tikzpicture}[scale=1.05]
    \begin{scope}[yshift=3.4cm]
      \fill[spyblue!35] (0,0) rectangle (12,1.6);
      \draw[guide] (0,1.6) -- (12,1.6);
      \draw[<->, gray!80!black, line width=0.5pt] (-0.35,0) -- node[left] {$\epsilon'$} (-0.35,1.6);
      \dust{0}{12}{0}{1}{0.35}
      \node[spy] (s) at (5.62,1.32) {};
      \draw[guide, black!60] (5.62,1.22) -- (5.62,0.05);
      \fill (5.62,0) circle (1.6pt) node[below=2pt] {$P$};
      \draw[->, line width=0.7pt] (5.4,-0.42) -- (4.6,-0.42);
      \draw[->, line width=0.7pt] (5.84,-0.42) -- (6.64,-0.42);
      \node[right] at (12.1,0) {$C$};
      \node at (0.4,2.0) {(a)};
    \end{scope}
    \fill[spyblue!35] (0,0) rectangle (12,1.6);
    \draw[guide] (0,1.6) -- (12,1.6);
    \dust{0}{12}{0}{1}{0.35}
    \draw[wall] (4.55,0) -- (8.1,0);
    \draw[spypath, densely dashed, -{Stealth[length=4pt]}] (5.62,1.3) .. controls (5.9,1.1) and (6.2,1.0) .. (6.3,0.88);
    \node[spy] at (6.32,0.8) {};
    \draw[guide, black!60] (6.32,0.7) -- (6.32,0.05);
    \fill (6.32,0) circle (1.6pt);
    \node at (6.05,0.22) {$P$};
    \draw[decorate, decoration={brace, mirror, amplitude=4pt}] (4.55,-0.12) -- node[below=4pt] {$\ge h$} (6.3,-0.12);
    \draw[decorate, decoration={brace, mirror, amplitude=4pt}] (6.34,-0.12) -- node[below=4pt] {$\ge h$} (8.1,-0.12);
    \node[right] at (12.1,0) {$C$};
    \node at (0.4,2.0) {(b)};
  \end{tikzpicture}
  \caption{Lemma~\ref{lma:dust-small-enough}. (a) The spy enters the strip of width $\epsilon'$ beside a curve $C$ carrying dust (motes in black), and we start building around the point $P$ of $C$ nearest to him. (b) Within $3\epsilon'/4$ seconds, whatever he does, $P$ lies on a complete stretch of wall reaching at least $h=\lambda\epsilon'\ell/(4L)$ on each side of it, which is what Lemma~\ref{lma:dust-wall-built} needs to keep pace with him wherever he then touches $C$.}
  \label{fig:small-enough}
\end{figure}
\begin{proof}
By Lemma~\ref{lma:dust-wall-built}, we need only make sure that, by the time the spy touches \(C\), there is a segment of wall of length at least \(\ell\delta/L\) on either side (Figure~\ref{fig:small-enough}). 

First, pick some \(\epsilon'\) such that \(\epsilon>\epsilon'>0\) and such that, as long as the spy is within a distance of \(\epsilon'\) of \(C\), the closest point \(P\) of \(C\) to the spy cannot move faster than \(1+\gamma\) as the spy moves. 

Now, let \(\delta\leq \lambda\epsilon'/4\). 

By Lemma~\ref{lma:dust-wall-built}, we only need to draw walls at rate \(\frac{L-\ell}{L}(1+\gamma)\) to keep ahead of the spy, as long as he first travels along a wall of length \(\ell\delta/L\leq \lambda\epsilon'/4\). 

We choose to draw no walls and do absolutely nothing as long as the spy is further than \(\epsilon'\) from \(C\). 

We now assume that the spy distorts space to move slightly faster than would necessarily be possible when within \(\epsilon'\) of \(C\). He may now move at a rate as much as 1 towards \(C\) and a rate as much as \(1+\gamma\) along \(C\) totally independently, meaning that he can now move at a speed of at most \(\sqrt{1+(1+\gamma)^2}\) if he is moving at maximum speed both towards \(C\) and along \(C\). With this independence, we now assume he moves towards \(C\) at rate 1 at all times, which is optimal. 

Now, we examine the motion of \(P\). We must be able to use Lemma~\ref{lma:dust-wall-built} in the next \(\epsilon'\) seconds as \(P\) can move at up to a rate of \(1+\gamma\) meters a second. We can use Lemma~\ref{lma:dust-wall-built} the moment \(P\) is surrounded on both sides by walls of length \(\lambda\epsilon'\ell/4L\). This means that \(P\) cannot cross a wall of length \(2\lambda\epsilon'\ell/4L=\lambda\epsilon'\ell/2L\), as \(P\) would be in the middle of that wall at some point and thus the spy would be kept up with by Lemma~\ref{lma:dust-wall-built}.

Over the course of the \(\epsilon'\) seconds we have, and thus the \(\epsilon'\lambda\geq 4\delta\) length of wall we can draw, we do the following strategy:

\begin{itemize}
    \item If \(P\) is on a length of wall where, on one side, there is at least \(\lambda\epsilon'\ell/2L\) wall, we draw wall on the other side. (If both sides have that much wall, we're done by Lemma~\ref{lma:dust-wall-built}.)
    \item Otherwise, if \(P\) is on a length of wall and is not moving, we draw wall equally on both sides. 
    \item Otherwise, if \(P\) is on a length of wall and is moving, we draw wall on the side it is moving towards. 
    \item Otherwise, as \(P\) is not on a length of wall, if the first length of wall on either of the two sides of \(P\) is of length at least \(\lambda\epsilon'\ell/2L\) wall, we draw wall from the first length of wall on the other side towards \(P\). (If both sides have that much wall, then we can draw wall from either side.)
    \item Otherwise, draw wall from the first length of wall on either side towards \(P\).
\end{itemize}

First of all, if \(P\) doesn't move, we either extend the wall \(P\) is on to at least \(\lambda\epsilon'\ell/2L\) on either side of \(P\), as \(\lambda\epsilon'\ell/2L<\epsilon'\lambda/2\), or we fill in the gap between motes of dust that \(P\) is on, as each gap is of length \(\delta(1-\ell/L)<\delta<\epsilon'\lambda\) and then by Lemma~\ref{lma:dust-wall-built} we are done as there is a full mote of dust on either side now.

Now, if \(P\) does move but never moves onto a mote of dust or off of a mote of dust, \(P\) must remain on its mote of dust or in its gap, and the above applies (noting that, if \(P\) moves to one side of its mote of dust, that side will continue to expand until it covers the \(\delta(1-\ell/L)\) distance and collides with the next mote of dust, triggering Lemma~\ref{lma:dust-wall-built}).

If \(P\) moves off of a mote of dust, but never moves onto another one, then \(P\) will be built over if \(P\) moves off before \(3\epsilon'/4\) seconds have elapsed, as \(\epsilon'/4\) is sufficient to fill in any gap between two motes of dust. But if \(P\) stays on its mote of dust for longer than \(\epsilon'/2\) seconds, then as above both sides of the mote of dust will either be built too far away from \(P\) or will build all the way over to the next mote of dust. 

Finally, if \(P\) ever moves onto a mote of dust, then we will be building opposite it if it tries to move across it, which by Lemma~\ref{lma:dust-double-sided} we can keep up with. Therefore, \(P\) cannot ever cross over an entire mote of dust and reach another gap. If it should spend at least \(\epsilon'/4\) seconds trying, it will be caught in the requisite length of wall for Lemma~\ref{lma:dust-wall-built} yet again. Therefore, \(P\) can only ever touch at most two motes of dust and one gap between them, as if it leaves a mote of dust, it can at most touch the next mote of dust but can never cross over to a third. And if a mote of dust is doubled in length, which takes less than \(\epsilon'/4\) time, then it is never built further and all remaining time will be used to build walls on the other mote of dust or on the gap. 

It takes at most \(\epsilon'/4\) time to build up each mote and at most \(\epsilon'/4\) time to fill in the gap between them, and so in at most \(3\epsilon'/4<\epsilon'\) seconds, regardless of what the spy does, \(P\) will be trapped between two lengths of at least \(\lambda\epsilon'\ell/2L\) wall, and thus whenever the spy arrives at \(C\), he will be blocked in by two lengths of at least \(\lambda\epsilon'\ell/2L\) wall and by Lemma~\ref{lma:dust-wall-built} we can keep pace with him along \(C\) with our \(\lambda\). 

\end{proof}

This now gives us that we can treat dust as continuous progress towards wall completion: if \(\ell/L=1/2\), we can say that the wall is 50\% complete, and that if the spy ever touches it, we can keep pace with him at a rate of \(1/2\) meter of wall per second. As our goal is only to show that \(\lambda=1/2+\epsilon\) can contain the spy, the factor \(1+\gamma\) is absorbed into that \(\epsilon\).

We may use this to simplify the proof of the following lemma.

\begin{lemma}[The Uncrossable Line]
\label{lma:strong-border}
Given \(1/2<\lambda\leq 2/3\) and an infinitely long straight line carrying dust of completion \(c>2-3\lambda\), we can prevent the spy from ever crossing the line, provided that he starts at distance at least \(2\) from it.
\end{lemma}
\begin{proof}
Since \(c>2-3\lambda\), we may choose \(\mu\) with \(1/2<\mu<\lambda\) and \(c\geq 2-3\mu\). We run the whole construction below as if our rate were only \(\mu\), and keep the spare rate \(\lambda-\mu>0\) for the factor \(1+\gamma\) in Lemma~\ref{lma:dust-small-enough}, for its approach phases, and for the corners (see Remark~\ref{rmk:allocation}). To keep the notation light, we write \(\lambda\) for \(\mu\) in the rest of this proof and in Remark~\ref{rmk:allocation}, so that \(c\geq 2-3\lambda\) and every budget below is a budget at rate \(\mu\).

Suppose the spy starts at \((0,-1)\) and the line is \(y=1\). If he goes below the line \(y=-1\), we stop building walls and do nothing. If he is between \(y=-1\) and \(y=0\), then we build at \(y=1\) around his position to completion \(c+\lambda/2\). As we can add completion \(\lambda/2\) at a rate of two meters of line per second, we can do so twice as fast as the spy can move, and by the time he gets to \(y=0\) by any path, we have built at least a distance of one meter on either side of him on \(y=1\).

Once the spy gets to \(y=0\), which we may assume without loss of generality occurs at \((0,0)\), we mark out a rectangular cell with corners \((-1,0)\), \((1,0)\), \((-1,1)\), and \((1,1)\). By Lemma~\ref{lma:dust-small-enough}, we need only get the top and sides of this rectangle to \(1-\lambda\) completion in order to prevent the spy from leaving the box by anywhere but the bottom. The cell, and the allocation described below, are shown in Figure~\ref{fig:cell}.

\begin{figure}[H]
  \centering
  \begin{tikzpicture}[scale=2.5]
    \fill[regA] (-1,0) -- (0,0) -- (-1,1) -- cycle;
    \fill[regA] (1,0) -- (0,0) -- (1,1) -- cycle;
    \fill[regB] (0,0) -- (-1,1) -- (1,1) -- cycle;
    \draw[guide] (0,0) -- (-1,1); \draw[guide] (0,0) -- (1,1);
    \node at (-0.72,0.3) {$A$}; \node at (0.72,0.3) {$A$}; \node at (-0.38,0.74) {$B$};
    \draw[guide] (-2.35,0) -- (2.35,0); \node[right, gray!50!black] at (2.35,0) {\small $y=0$};
    \draw[guide] (-2.35,-1) -- (2.35,-1); \node[right, gray!50!black] at (2.35,-1) {\small $y=-1$};
    \dust{-2.35}{-1}{1}{0.2}{0.06}
    \dust{1}{2.35}{1}{0.2}{0.06}
    \dust{-1}{1}{1}{0.2}{0.14}
    \node[right] at (2.35,1) {\small $y=1$};
    \vdust{-1}{0}{1}{0.2}{0.1}
    \vdust{1}{0}{1}{0.2}{0.1}
    \node[left] at (-1,0.5) {\small $W_L$}; \node[right] at (1,0.5) {\small $W_R$};
    \foreach \t in {-1,1,2} \node[below, gray!50!black] at (\t,-0.02) {\scriptsize $\t$};
    \draw[gray!70, dashed, line width=0.6pt] (1,0) -- (2,0) -- (2,1);
    \node[gray!50!black] at (1.55,0.22) {\small next cell};
    \node[spy] at (0,-1) {};
    \draw[spypath, densely dashed] (0,-0.94) -- (0,-0.03);
    \fill (0,0) circle (0.7pt);
    \node[below right=-1pt] at (0,0) {\small $(0,0)$};
    \draw[spypath, -{Stealth[length=5pt]}] (0.02,0.02) -- (0.02,0.955) -- (0.955,0.955) -- (0.955,0.12);
  \end{tikzpicture}
  \caption{Lemma~\ref{lma:strong-border}. When the spy first reaches $y=0$ we mark out the cell $[-1,1]\times[0,1]$. Above it the line $y=1$ has been raised to completion $c+\lambda/2$ (longer motes); elsewhere it has completion $c$. The side walls carry dust at completions at least $W_L$ and $W_R$, which are $(1-\lambda)|x|$ on the nearer wall and $(2\lambda-1)|x|$ on the farther one in the regions marked $A$, and $\frac{\lambda}{2}y\mp ax$ in the region marked $B$. The red path is the decisive one: up to the top, along it to a corner, and down the side wall. If the spy leaves through the bottom and reaches $x=1$, the next cell $[1,2]\times[0,1]$ is completed within one second.}
  \label{fig:cell}
\end{figure}
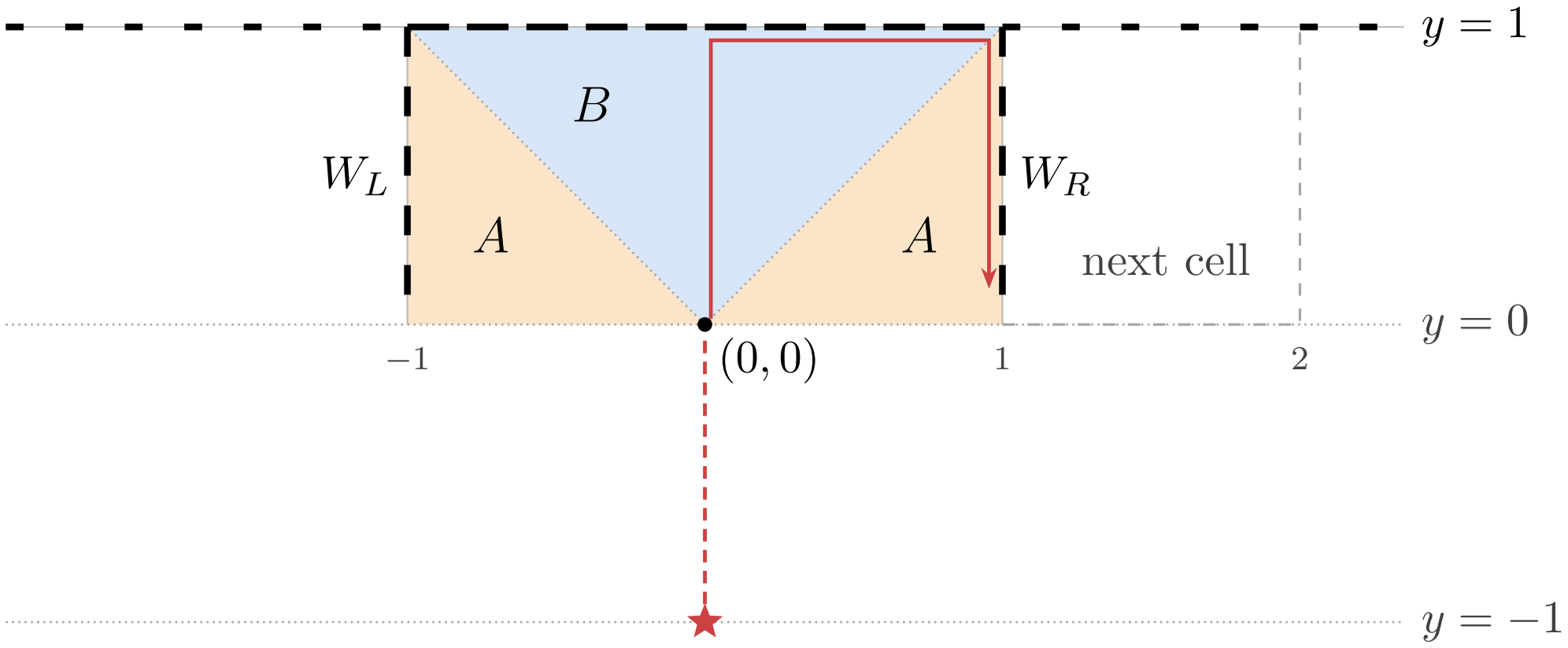

First, note that the horizontal wall is already more than complete enough, since \(c+\lambda/2\geq 2-5\lambda/2\geq 1-\lambda\), and that after \(2(1-\lambda)/\lambda\) seconds (between \(1\) and \(2\), given our bounds), if the spy doesn't touch any walls, the vertical ones will be complete enough too. Therefore, the spy must run to and touch a wall, and spend no more than \(2(1-\lambda)/\lambda\) seconds not touching a wall.

Suppose the spy runs to the horizontal wall, making contact with it at the point \((x,1)\); by symmetry we may assume that \(0\leq x\leq 1\), so that the right wall is the closer one. This takes him time at least \(\sqrt{1+x^2}\geq1\). As the horizontal wall is at completion \(c+\lambda/2\geq 2-5\lambda/2\), it requires only \(1-(2-5\lambda/2)=5\lambda/2-1\) meters of wall a second to keep up with him. Suppose he then runs along the horizontal wall to one of the two vertical walls. As \(\lambda\leq 2/3\), we see that \(5\lambda/2-1\leq \lambda\), and thus, while we keep up with the spy, whichever way he chooses to run, we save and can use
\[a=\lambda-\Bigl(\frac{5\lambda}{2}-1\Bigr)=1-\frac{3\lambda}{2}\]
meters of wall per second. Note that if the spy chooses to backtrack along the horizontal wall, he is strictly worse off, so whichever vertical wall he first commits to must be the wall he continues towards. Below we often use the identities
\[1-\lambda=\frac{\lambda}{2}+a\qquad\text{and}\qquad 2\lambda-1=\frac{\lambda}{2}-a,\]
and the bounds \(0\leq a\leq \lambda/2\), which hold for \(1/2\leq\lambda\leq 2/3\).

If he runs to the closer wall, he takes time \(1-x\), and so we recover \((1-x)a\) of the \(1-\lambda\) completion that this wall needs. This leaves a remainder of
\[(1-\lambda)-(1-x)a=\frac{\lambda}{2}+ax\]
needed on this wall at the moment the spy touches the horizontal wall. Similarly, if he runs to the farther wall, he takes time \(1+x\), and this leaves a remainder of
\[(1-\lambda)-(1+x)a=\frac{\lambda}{2}-ax\ \geq\ 2\lambda-1\ \geq\ 0\]
needed on that wall.

First, we note that these two remainders total \(\lambda\), which is fortunately no more than the \(\lambda\sqrt{1+x^2}\) of wall we can build before the spy touches the horizontal wall. But we must use this wall efficiently, as the closer \(\lambda\) is to \(1/2\), the less slack we have; the spy may also run straight to a vertical wall, or climb one vertical wall and then run along the whole top to the other. To ensure that we always have enough, when the spy is at some position \((x,y)\) in the rectangle, we allocate walls such that the left wall has completion at least
\[W_L(x,y)=\max\Bigl(-(1-\lambda)x,\ (2\lambda-1)x,\ \frac{\lambda}{2}\,y-ax\Bigr)\]
and the right wall has completion at least
\[W_R(x,y)=\max\Bigl((1-\lambda)x,\ -(2\lambda-1)x,\ \frac{\lambda}{2}\,y+ax\Bigr).\]
(More precisely, we evaluate \(W_L\) and \(W_R\) at the point \(\bigl(x/(1-\epsilon'),\,y/(1-\epsilon')\bigr)\), clamped to the rectangle, where \(\epsilon'\) is as in Lemma~\ref{lma:dust-small-enough}. Each requirement then already has its final value when the spy comes within \(\epsilon'\) of the corresponding wall, so the approach phase of Lemma~\ref{lma:dust-small-enough} never has to compete with growth of the requirements.) Both functions are non-negative and vanish at \((0,0)\), so nothing needs to be built in advance. For each wall, the first term provides the \(1-\lambda\) needed if the spy runs straight to that wall; the second provides the \(2\lambda-1=(1-\lambda)-2a\) needed if he climbs the opposite wall and then runs along the whole top; and the third provides the remainders computed above, which are its values at \((x,1)\). In Remark~\ref{rmk:allocation} we check that maintaining these completions never requires building walls faster than \(\lambda\), even while we keep pace with the spy along a wall, and that each vertical wall has completion \(1-\lambda\) whenever he reaches it. While the spy is below the rectangle, between \(y=-1\) and \(y=0\) with \(-1\leq x\leq 1\), we maintain \(W_L(x,0)\) and \(W_R(x,0)\) instead; by the same calculation, this also never requires building faster than \(\lambda\).

But this now gives us that, by this wall allocation method, the spy cannot leave the rectangle from the top, left, or right sides. Instead, he must return to \(y=0\). From here, he must be between \((-1,0)\) and \((1,0)\).

We continue in this way until the spy arrives at the line \(x=-1\) or \(x=1\). Without loss of generality, suppose this is \(x=1\). The right wall of the rectangle then has completion at least \(W_R(1,0)=1-\lambda\). Over the next second, we build the part of the line \(y=1\) from \((1,1)\) to \((2,1)\), and a wall on \(x=2\) from \((2,0)\) to \((2,1)\), to \(1-\lambda\) completion, working outward from the points nearest the spy. We can do this in one second as the required amount of wall is at most \(1-\lambda-c\) for the horizontal wall and \(1-\lambda\) for the vertical wall. The sum is
\[2-2\lambda-c\leq 2-2\lambda-(2-3\lambda)=\lambda\]
and therefore, as the spy cannot reach either wall before one second, all three walls of the cell \([1,2]\times[0,1]\) have completion \(1-\lambda\) by the time he can reach them, and by Lemma~\ref{lma:dust-small-enough} he cannot leave this cell except through its bottom either.

We can then apply this anywhere he now runs, keeping up with him, as he cannot move faster than one meter a second and we can fully build this cell structure at one meter a second.

Therefore, the spy cannot cross this line.
\end{proof}

\begin{remark}[The allocation in Lemma~\ref{lma:strong-border}]
\label{rmk:allocation}
Here are the calculations behind the allocation in the proof of Lemma~\ref{lma:strong-border}. As in that proof, \(\lambda\) here denotes the rate \(\mu\) at which we run the construction, which is slightly below our true rate; so \(1/2<\lambda\leq 2/3\), \(a=1-3\lambda/2\), and \(0\leq a\leq\lambda/2\). We first ignore the rescaling by \(1/(1-\epsilon')\), and return to it at the end.

\emph{The two regions.} For \(x\leq 0\), comparing the terms of \(W_L\) and of \(W_R\) gives
\[-(1-\lambda)x-\Bigl(\frac{\lambda}{2}\,y-ax\Bigr)=\frac{\lambda}{2}\bigl(|x|-y\bigr)
\qquad\text{and}\qquad
-(2\lambda-1)x-\Bigl(\frac{\lambda}{2}\,y+ax\Bigr)=\frac{\lambda}{2}\bigl(|x|-y\bigr),\]
using \(1-\lambda-a=\lambda/2\) and \(2\lambda-1+a=\lambda/2\); the remaining terms are non-positive. The case \(x\geq0\) is symmetric. So the rectangle splits along the two segments \(y=|x|\) into a region \(A=\{|x|\geq y\}\), next to the bottom corners, and a region \(B=\{|x|\leq y\}\), under the top. In \(A\), for \(x\leq0\),
\[W_L=(1-\lambda)|x|,\qquad W_R=(2\lambda-1)|x|,\]
and symmetrically for \(x\geq0\); in \(B\),
\[W_L=\frac{\lambda}{2}\,y-ax,\qquad W_R=\frac{\lambda}{2}\,y+ax.\]
In particular \(W_L,W_R\geq0\) everywhere, and \(W_L(0,0)=W_R(0,0)=0\).

\emph{The rate in the interior.} A wall, once built, cannot be removed, so what we must pay while the spy moves with velocity \(v\), \(|v|\leq1\), is the sum of the positive parts
\[(\nabla W_L\cdot v)^+ +(\nabla W_R\cdot v)^+,\]
rather than the gradient of \(W_L+W_R\). In \(A\) with \(x<0\), \(\nabla W_L=(-(1-\lambda),0)\) and \(\nabla W_R=(-(2\lambda-1),0)\), so both requirements grow exactly when \(v_x<0\), and the cost is \(\bigl((1-\lambda)+(2\lambda-1)\bigr)|v_x|=\lambda|v_x|\leq\lambda\); the case \(x>0\) is symmetric. In \(B\), \(\nabla W_L=(-a,\lambda/2)\) and \(\nabla W_R=(a,\lambda/2)\). If both requirements grow, the cost is \(\lambda v_y\leq\lambda\); if only one does, it is at most \(\sqrt{a^2+\lambda^2/4}\leq\lambda/\sqrt2<\lambda\). On the boundary \(y=|x|\), the computation above shows that the terms of \(W_L\) and of \(W_R\) trade places at the same moment, so the cost there is that of the region the spy moves into; and on \(x=0\) the formulas for \(B\) agree on both sides. Hence maintaining \(W_L\) and \(W_R\) never needs a rate above \(\lambda\) inside the rectangle. Below the rectangle we use \(W_L(x,0)\) and \(W_R(x,0)\), which are given by the formulas for \(A\), and the same bound \(\lambda|v_x|\) holds.

\emph{Along the top.} On \(y=1\), which lies in \(B\), while the spy runs a distance \(s\) along the top, keeping pace with him costs at most \(\bigl(1-(c+\lambda/2)\bigr)s\leq(5\lambda/2-1)s\), one of \(W_L\) and \(W_R\) grows by \(as\), and the other shrinks. The total is at most \((5\lambda/2-1+a)s=\lambda s\).

\emph{Along a side wall.} On \(x=-1\), which lies in \(A\), the requirements \(W_L=1-\lambda\) and \(W_R=2\lambda-1\) do not depend on \(y\), so while the spy runs along the left wall we pay only for keeping pace with him there, which by Lemma~\ref{lma:dust-small-enough} costs at most \(1-(1-\lambda)=\lambda\) per second. The right wall is symmetric.

\emph{The completions suffice.} Since \(W_L(-1,y)=W_R(1,y)=1-\lambda\) for every \(0\leq y\leq 1\), each vertical wall has completion at least \(1-\lambda\) whenever the spy touches it, which is all that Lemma~\ref{lma:dust-small-enough} requires, and the top always has completion \(c+\lambda/2\geq1-\lambda\). As a check, at \((x,1)\) with \(0\leq x\leq 1\) the values \(W_R(x,1)=\lambda/2+ax\) and \(W_L(x,1)=\lambda/2-ax\) are exactly the remainders computed in the proof, and on the left wall \(W_R=2\lambda-1=(1-\lambda)-2a\) is exactly what the right wall needs if the spy climbs to the top and runs its whole length.

\emph{Slack.} In the worst cases above, the cost is exactly the rate \(\mu\) at which we run the construction, and our true rate exceeds \(\mu\). The spare pays for three small extra costs: the factor \(1+\gamma\) in Lemma~\ref{lma:dust-small-enough}; the factor \(1/(1-\epsilon')\) by which evaluating \(W_L\) and \(W_R\) at \(\bigl(x/(1-\epsilon'),y/(1-\epsilon')\bigr)\) multiplies the rates above, which is what lets that lemma carry out its approach phase while the requirements stand still; and, at the corners \((\pm1,1)\), where the spy may touch two walls at once, completing short pieces of both walls in advance. All three are small once \(\gamma\) and \(\epsilon'\) are small compared with the spare rate. Some slack is necessary: if \(c=2-3\lambda\) and the formulas are written for the true rate itself, every bound above is attained, and nothing is left for these costs.
\end{remark}

This then gives us the following immediate result:

\begin{lemma}[The Uncrossable Curve]
\label{lma:strong-border-curve}
Given \(1/2<\lambda\leq 2/3\), any smooth closed curve \(C\) carrying dust of completion \(c>2-3\lambda\), and any \(\epsilon>0\), we can contain the spy as long as he starts at least a distance \(\epsilon\) inside it.
\end{lemma}
\begin{proof}
With the same argument as the one we used to straighten out the curve in the proof of Lemma~\ref{lma:dust-small-enough}, we can sacrifice an arbitrarily small fraction of \(\lambda\) to consider \(C\) to be straight when the spy is within \(\epsilon'\) of \(C\) for some \(\epsilon>\epsilon'>0\). As \(C\) is smooth, this means that we may treat \(C\) as an infinite straight line (though, of course, \(C\) is finite and as such if the spy runs all the way around it, he'll find himself contained with the original cells that stopped him the first time). Now, we may use Lemma~\ref{lma:strong-border} to show that we can prevent him from crossing \(C\) and thus contain him.
\end{proof}

\begin{lemma}[Wall Substitute]
\label{lma:wall-substitute}
Given \(1/2<\lambda\leq 2/3\) and any \(\epsilon>0\), we may replace any section of wall \(W\) with a strictly larger smooth closed curve which costs at most \(4-6\lambda+\epsilon\) per meter of wall replaced.
\end{lemma}
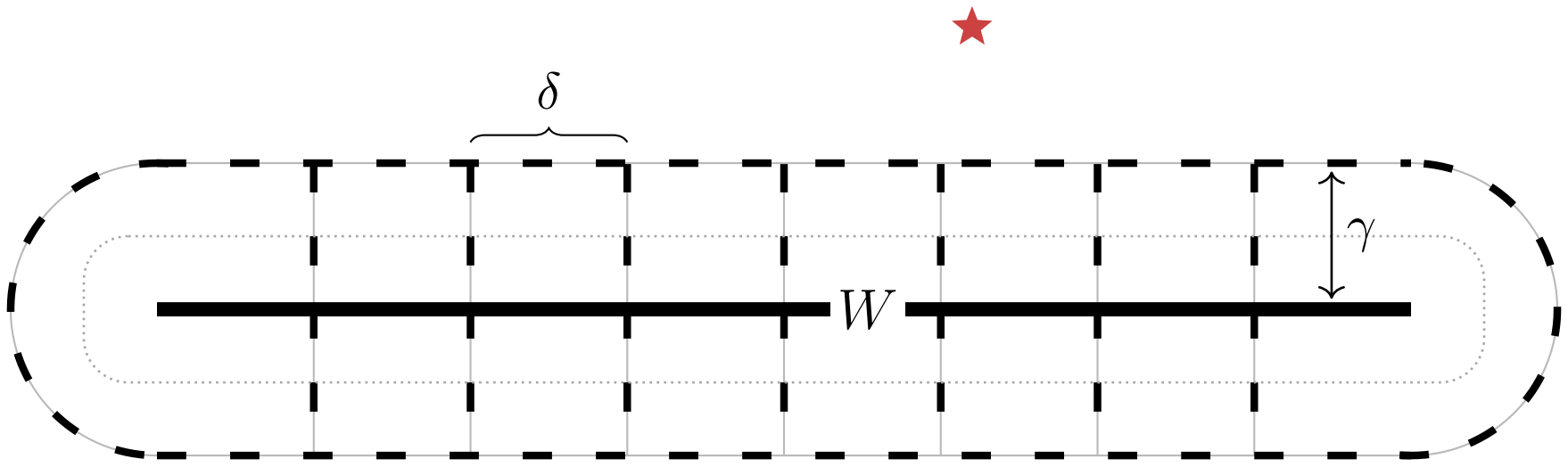
\begin{figure}[H]
  \centering
  \begin{tikzpicture}[scale=1.55]
    \def\g{0.7}
    \foreach \x in {0.75,1.5,...,5.3} {\vdust{\x}{-\g}{\g}{0.35}{0.14}}
    \dust{0}{6}{\g}{0.35}{0.14}
    \dust{0}{6}{-\g}{0.35}{0.14}
    \draw[gray!55, line width=0.4pt] (6,\g) arc (90:-90:\g);
    \draw[gray!55, line width=0.4pt] (0,-\g) arc (270:90:\g);
    \foreach \a in {85,57,...,-90} \draw[mote] ({6+\g*cos(\a)},{\g*sin(\a)}) arc (\a:\a-11.5:\g);
    \foreach \a in {265,237,...,90} \draw[mote] ({\g*cos(\a)},{\g*sin(\a)}) arc (\a:\a-11.5:\g);
    \draw[guide, rounded corners=0.33cm] (-0.35,0.35) -- (6.35,0.35) -- (6.35,-0.35) -- (-0.35,-0.35) -- cycle;
    \draw[line width=3pt, black] (0,0) -- (6,0);
    \node[fill=white, inner sep=1.5pt] at (3.4,0) {$W$};
    \draw[<->, line width=0.5pt] (5.62,0.05) -- node[right=-1pt] {\small $\gamma$} (5.62,{\g-0.04});
    \draw[decorate, decoration={brace, amplitude=3pt}] (1.5,{\g+0.1}) -- node[above=3pt] {\small $\delta$} (2.25,{\g+0.1});
    \node[spy] at (3.9,1.35) {};
  \end{tikzpicture}
  \caption{Lemma~\ref{lma:wall-substitute}. A wall $W$ (thick) is replaced by a loop of dust at distance $\gamma$ around it, with rungs of dust across the loop every $\delta$, all at completion $\kappa$, slightly above $2-3\lambda$. The rungs divide the inside of the loop into cells. By Lemma~\ref{lma:strong-border-curve}, the spy outside can never get within $\gamma/2$ of $W$ (dotted). The loop has length about $2|W|$, so the replacement costs about $(4-6\lambda)|W|$.}
  \label{fig:wall-substitute}
\end{figure}
\begin{proof}
Take a section of wall \(W\) and replace it (Figure~\ref{fig:wall-substitute}) with a smooth loop of partially completed wall at completion \(\kappa=2-3\lambda+\epsilon/8\) around it by some distance \(\gamma>0\). By reducing \(\gamma\), for any \(\gamma'>0\), we may reduce the length of this curve to \(2|W|+\gamma'\), where \(|W|\) is the length of \(W\). We may then consider the \(\delta\) that we are building the curve's dust at, and then every length of \(\delta\) along the loop we draw a partially completed wall at completion \(\kappa\) of length at most \(2\gamma\). As there are at most \(\lceil |W|/\delta\rceil\) of them, and they are of length at most \(2\gamma\) apiece, this means a total length of \(2\gamma\lceil |W|/\delta\rceil\) extra wall. This means the total length of partially completed wall is \(2|W|+\gamma'+2\gamma\lceil |W|/\delta\rceil\), and as \(2\gamma\lceil |W|/\delta\rceil\) is finite we can pick a \(\gamma\) small enough that \(\gamma'+2\gamma\lceil |W|/\delta\rceil<|W|\epsilon/(2\kappa)\). This then gives us a total length of wall required of
\[(2|W|+\gamma'+2\gamma\lceil |W|/\delta\rceil)\kappa<2|W|\kappa+\frac{|W|\epsilon}{2}=2|W|(2-3\lambda)+\frac{3|W|\epsilon}{4}\]
and thus a total length of wall required per meter of \(W\) of less than \(4-6\lambda+\epsilon\), as desired.

Then, by Lemma~\ref{lma:strong-border-curve}, which applies since \(\kappa>2-3\lambda\), setting its \(\epsilon=\gamma/2\), we have that the spy cannot enter within \(\gamma-\epsilon=\gamma/2\) of \(W\), meaning that the spy is restricted from entering a strictly larger area than a normal wall. Due to its infinitesimally-celled structure, all of the prior dust lemmas still apply to this curve as they would to a normal line of dust. 

We will call these structures, which are strictly superior to normal walls, ``walls''. 
\end{proof}

\begin{lemma}[Bootstrapping]
\label{lma:bootstrapping}
Given \(1/2<\mu<\lambda\leq 2/3\), building at rate \(\lambda\) we can draw ``walls'' at a rate of \(\frac{\mu}{4-6\mu}\) meters a second.
\end{lemma}
\begin{proof}
Let \(\epsilon=6(\lambda-\mu)>0\). By Lemma~\ref{lma:wall-substitute}, we may draw ``walls'' which require at most \(4-6\lambda+\epsilon=4-6\mu\) meters of wall per meter. Therefore, as we can construct \(\lambda\) meters of wall a second, we can construct
\[\frac{\lambda}{4-6\mu}>\frac{\mu}{4-6\mu}\]
meters of ``wall'' a second.
\end{proof}

\begin{lemma}[Recursive Step]
\label{lma:recursive-dust}
If, for some \(L_1>1/2\), it is possible to contain the spy at every rate \(\lambda>L_1\), then it is possible to contain the spy at every rate \(\lambda>L_2\), where \(L_2=\frac{4L_1}{1+6L_1}\).
\end{lemma}
\begin{proof}
Note that \(1/2<L_2<2/3\). Given \(\lambda>L_2\), we may assume that \(\lambda\leq 2/3\), since a larger rate can only help (we may simply build less). Choose \(\mu\) with \(L_2<\mu<\lambda\). The map \(x\mapsto x/(4-6x)\) is increasing on \((1/2,2/3)\), and it takes \(L_2\) to \(L_1\), since
\[\frac{L_2}{4-6L_2}=L_1\iff L_2=4L_1-6L_1L_2\iff L_2(1+6L_1)=4L_1.\]
So by Lemma~\ref{lma:bootstrapping}, building at rate \(\lambda\) we can draw ``walls'' at the rate \(\frac{\mu}{4-6\mu}>L_1\). As ``walls'' are strictly better than walls for catching the spy, running the strategy for that rate with ``walls'' in place of walls contains him.
\end{proof}

We note that the above lemma also does apply to \(L_1>2/3\), though the bound is extremely suboptimal as with \(L_1>2/3\), we may use the above lemmas to prevent the spy from crossing a curve with zero completion, allowing us to replace all walls with zero-completion walls. If we apply Lemma~\ref{lma:recursive-dust} to, say, \(\lambda=L_1=4\), which we know can contain the spy by \cite{blob} as it contains the strictly more difficult blob, then it will give us an \(L_2\) such that we can draw four meters of ``wall'' per second with \(\lambda=L_2\). 

This, finally, gives us our theorem. 

\begin{theorem}[Upper Bound]
\label{thm:upper-bound}
It is possible to contain the spy with probability one at any rate \(\lambda>1/2\).
\end{theorem}
\begin{proof}
Recursively applying Lemma~\ref{lma:recursive-dust}, we create the recurrence relation
\[\lambda_n=\frac{4\lambda_{n-1}}{1+6\lambda_{n-1}}\]
with the above arbitrary starting point of \(\lambda_1=4\), and for every \(n\) the spy can be contained at every rate above \(\lambda_n\). This has the solution
\[\lambda_n=\frac{1}{2-7\cdot 4^{-n}},\]
which rapidly converges to \(1/2\) as \(n\) goes to infinity, so every \(\lambda>1/2\) exceeds some \(\lambda_n\).

These strategies contain the spy in finite time when we know where he is. By Remark~\ref{rmk:approx} they still do when we know his position only to within a sufficiently small \(\eta>0\), and so, by Lemma~\ref{lma:visible-spy}, the invisible spy can be contained with probability one.
\end{proof}

This proves the upper bound.

\begin{remark}[Approximate knowledge of the spy's position]
\label{rmk:approx}
Lemma~\ref{lma:visible-spy} requires a strategy that works when we know the spy's position only to within some \(\eta>0\), and the strategy of this section has room for this. Fix \(\gamma>0\). Instead of the spy, we track a point \(z\) that starts at our first estimate and always moves at speed \(1+\gamma\) towards our latest one. Since the spy moves at speed at most \(1\), \(z\) stays within a distance \(\rho=C_\gamma\eta\) of him, where \(C_\gamma\) depends only on \(\gamma\). We run the strategy of this section against \(z\) as if it were the spy. Since \(z\) moves at speed at most \(1+\gamma\), this costs a factor \(1+\gamma\) in the rate, by rescaling time. We also make three adjustments, each of size \(O(\rho)\):
\begin{itemize}
    \item every threshold on the spy's distance (the \(\epsilon'\) of Lemma~\ref{lma:dust-small-enough}, and the lines \(y=-1\), \(y=0\), and \(x=\pm1\) of Lemma~\ref{lma:strong-border}) is moved by \(\rho\) towards the spy, so that we act no later than we would if we knew exactly where he is;
    \item every wall that Lemma~\ref{lma:dust-small-enough} builds around a point of a curve is extended a further \(\rho\) on each side, so that the spy cannot slip past the end of a wall that would just have stopped \(z\);
    \item each vertical wall of a cell in Lemma~\ref{lma:strong-border} is given an extra completion \(\rho\) when the cell is marked out. Since \(W_L\) and \(W_R\) are Lipschitz with constant at most \(1\), maintaining them at \(z\) then keeps both walls above their requirements at the spy's true position.
\end{itemize}
The extra cost tends to \(0\) with \(\eta\), so, like the factor \(1+\gamma\), it is absorbed into the \(\epsilon\) in \(\lambda=1/2+\epsilon\).
\end{remark}

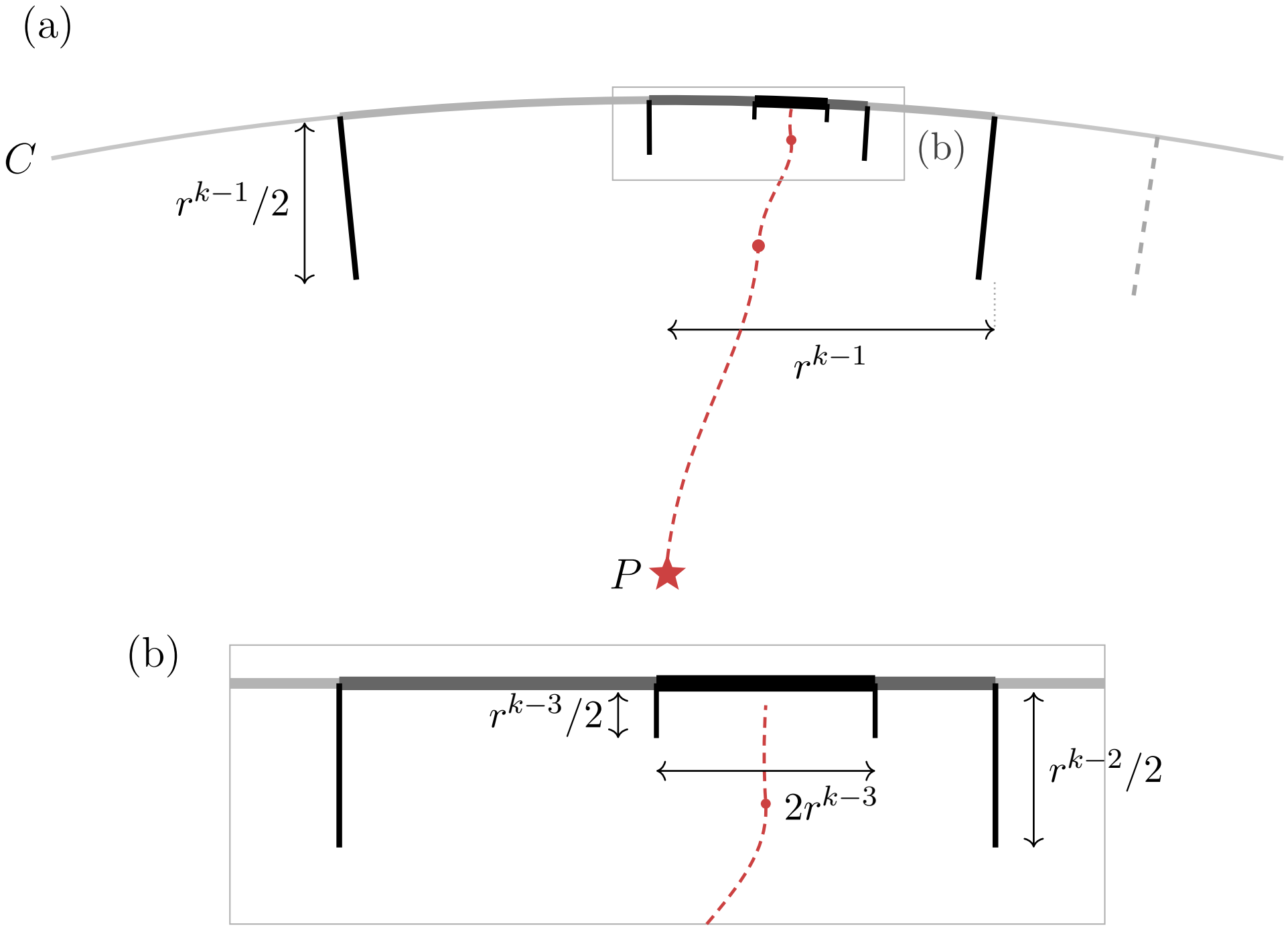
\begin{figure}[H]
  \centering
  \begin{tikzpicture}[scale=0.36]
    \def\R{90}
    \newcommand{\cpt}[2]{({(\R-(#2))*sin(deg((#1)/\R))},{(\R-(#2))*cos(deg((#1)/\R))-\R})}
    \newcommand{\carc}[4]{\draw[#4] \cpt{#1}{0} arc ({90-deg((#1)/\R)}:{90-deg((#2)/\R)}:\R);}
    \newcommand{\fence}[3]{\draw[#3] \cpt{#1}{0} -- \cpt{#1}{#2};}
    \carc{-17}{17}{}{gray!45, line width=1.2pt}
    \carc{-9}{9}{}{gray!60, line width=2.2pt}
    \carc{-0.5}{5.5}{}{gray!80!black, line width=2.8pt}
    \carc{2.4}{4.4}{}{black, line width=3.4pt}
    \node[left] at \cpt{-17}{0} {$C$};
    \fence{-9}{4.5}{line width=1.6pt}
    \fence{9}{4.5}{line width=1.6pt}
    \fence{13.5}{4.5}{line width=1.2pt, dashed, gray!70}
    \fence{-0.5}{1.5}{line width=1.4pt}
    \fence{5.5}{1.5}{line width=1.4pt}
    \fence{2.4}{0.5}{line width=1.2pt}
    \fence{4.4}{0.5}{line width=1.2pt}
    \draw[<->, line width=0.5pt] (0,-6.3) -- node[below] {\small $r^{k-1}$} (8.98,-6.3);
    \draw[guide] (8.98,-5.0) -- (8.98,-6.3);
    \draw[<->, line width=0.5pt] (-9.95,-0.62) -- node[left] {\small $r^{k-1}/2$} (-9.95,-5.05);
    \node[spy, minimum size=11pt] at (0,-13) {};
    \node[left=3pt] at (0,-13) {$P$};
    \draw[spypath, densely dashed] (0,-12.6) .. controls (0.4,-9) and (2.3,-7) .. (2.5,-4)
          .. controls (2.6,-2.6) and (3.5,-2) .. (3.4,-1.1) .. controls (3.35,-0.8) and (3.35,-0.5) .. (3.4,-0.25);
    \fill[spyred] (2.5,-4) circle (5pt); \fill[spyred] (3.4,-1.1) circle (4pt);
    \draw[gray!60, line width=0.4pt] (-1.5,0.35) rectangle (6.5,-2.2);
    \node[gray!50!black, above right=-1pt] at (6.5,-2.2) {\small (b)};
    \node at (-17,2) {(a)};
    \begin{scope}[shift={(-7.5,-16)}, scale=3]
      \node at (-2.2,0.25) {(b)};
      \draw[gray!60, line width=0.4pt] (-1.5,0.35) rectangle (6.5,-2.2);
      \draw[gray!60, line width=3pt] (-1.5,0) -- (6.5,0);
      \draw[gray!80!black, line width=3.8pt] (-0.5,0) -- (5.5,0);
      \draw[black, line width=4.6pt] (2.4,0) -- (4.4,0);
      \draw[line width=1.6pt] (-0.5,0) -- (-0.5,-1.5);
      \draw[line width=1.6pt] (5.5,0) -- (5.5,-1.5);
      \draw[line width=1.4pt] (2.4,0) -- (2.4,-0.5);
      \draw[line width=1.4pt] (4.4,0) -- (4.4,-0.5);
      \draw[spypath, densely dashed] (2.86,-2.2) .. controls (3.2,-1.8) and (3.42,-1.5) .. (3.4,-1.1)
            .. controls (3.38,-0.8) and (3.38,-0.5) .. (3.4,-0.2);
      \fill[spyred] (3.4,-1.1) circle (1.3pt);
      \draw[<->, line width=0.5pt] (5.85,-0.08) -- node[right] {\small $r^{k-2}/2$} (5.85,-1.5);
      \draw[<->, line width=0.5pt] (2.05,-0.08) -- node[left] {\small $r^{k-3}/2$} (2.05,-0.5);
      \draw[<->, line width=0.5pt] (2.4,-0.8) -- node[pos=0.8, below] {\small $2r^{k-3}$} (4.4,-0.8);
    \end{scope}
  \end{tikzpicture}
  \caption{Jungreis's construction, drawn with $r=3$ and $k=3$ so that three scales fit; in the construction $r$ is large. The arc is part of $C$, and the spy starts at $P$, at distance $r^k$ from the origin. Two walls of length $r^{k-1}/2$ hang from $C$ at horizontal distance $r^{k-1}$ on either side of $P$. As the spy rises (red dots mark the later phases), walls $r$ times smaller are hung around him, and each phase adds a little more wall on $C$ between the current pair (darker). The dashed wall is built only if he goes around a wall. Panel (b) magnifies the boxed region next to $C$, where the smaller walls hang.}
  \label{fig:jungreis}
\end{figure}

Following this proof, another proof was found by Doug Jungreis. We outline his method here, without details; see Figure~\ref{fig:jungreis}.

Let \(\lambda=1/2+\epsilon\). For large \(r\), we build a circle \(C\) of radius \(1+r+r^2+\cdots+r^k\), where \(k\) is roughly \(1/\epsilon\).

\emph{Phase 1.} Until the spy reaches distance \(r^k\) from the origin, build uniformly around \(C\).

\emph{Phase 2.} Once the spy reaches some point \(P\) at distance \(r^k\) from the origin (assume that \(P\) is on the positive \(y\)-axis), we build two vertical walls of length \(r^{k-1}/2\), each incident to \(C\), at distance \(r^{k-1}\) to the left and to the right of \(P\). As we build these, we have \(\epsilon r^{k-1}\) of extra wall, which we use to build additional wall on \(C\) between the two vertical walls. If the spy stays between the two vertical walls, then we proceed to Phase~3. If he goes around one of the vertical walls, then we build another vertical wall, also of length \(r^{k-1}/2\), at distance \(r^{k-1}/2\) from the wall that he went around. We repeat this as long as he goes around walls.

\emph{Phase 3.} This phase is like Phase~2, scaled down by a factor of \(r\). We assume that the spy stays between two of the vertical walls. If he reaches distance \(r^k+r^{k-1}\) from the origin, or comes within distance \(r^{k-2}\) of one of the vertical walls, then we build two walls of length \(r^{k-2}/2\). We also add \(\epsilon\) more wall around \(C\).

We iterate \(k\) times, shrinking by a factor of \(r\) each time.

\section{The lower bound}
\label{sec:lower}

First, we pass to a limit that weakens the spy: we assume that we always know
exactly where he is. There is now no uncertainty in the spy's motion, so all
strategies are deterministic: instead of containing the spy with probability
one, a strategy either contains him in finite time or not at all. There is no point in building walls randomly when the spy's location and motion are fully known.

With that done, we follow M\'{a}th\'{e}'s work~\cite{mathe} closely.

We call a wall-building strategy \emph{Nice} if it never draws a wall over a
point that the spy has occupied at any earlier time. A Nice strategy may build a
wall that crosses the spy's previous path, but the points of the path remain
wall-free, so the spy can, in effect, climb over the wall along his exact
previous path.

\begin{lemma}[Nice is equivalent]
\label{lma:niceness}
For any given $\lambda$, there is a strategy that contains the spy in finite
time if and only if there is a Nice strategy that contains the spy in finite
time.
\end{lemma}
\begin{proof}
The backward direction is trivial. Given a Nice strategy, performing exactly
the same strategy (possibly also forbidding the spy to cross a wall where it
meets his previous path, which costs length $0$) contains the spy.

Now consider the forward direction. It follows directly, with no real change,
from M\'{a}th\'{e}'s Theorem~2.4 (whose proof rests on his Claim~2.6), but we
restate the argument here for convenience.

For any wall-building strategy, the set of walls is a monotone function of the
spy's path so far, that is, of both his current location and his previous
path. If there is a strategy that contains the spy, then for any path the spy
might run, the strategy guarantees his capture. Now suppose we force our
strategy to be Nice, so that the spy can run back along his previous path,
crossing walls where the path crossed a wall we built. If the spy does not do
this, the Nice strategy still contains him. If he does, then he is in the same
location twice, just moving in the other direction. We may then do whatever the
original strategy would have done if the spy had, the first time he reached
this point, gone this other way. That strategy would have captured the spy, and
the Nice strategy cannot have fewer walls than the original would have had at
that point, since the two strategies agree up to that point.

Since the spy can reverse direction along his previous path to cross a wall
only finitely many times, and the original strategy contained him in finite
time, the Nice strategy also contains him in finite time.

\begin{figure}[H]
  \centering
  \includegraphics[width=0.3\linewidth]{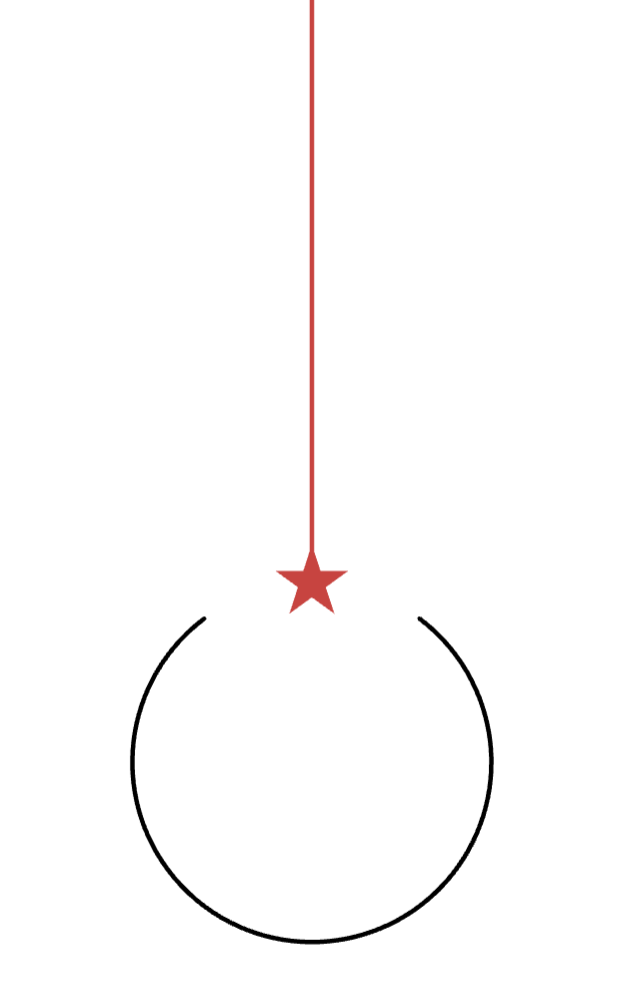}
  \includegraphics[width=0.26\linewidth]{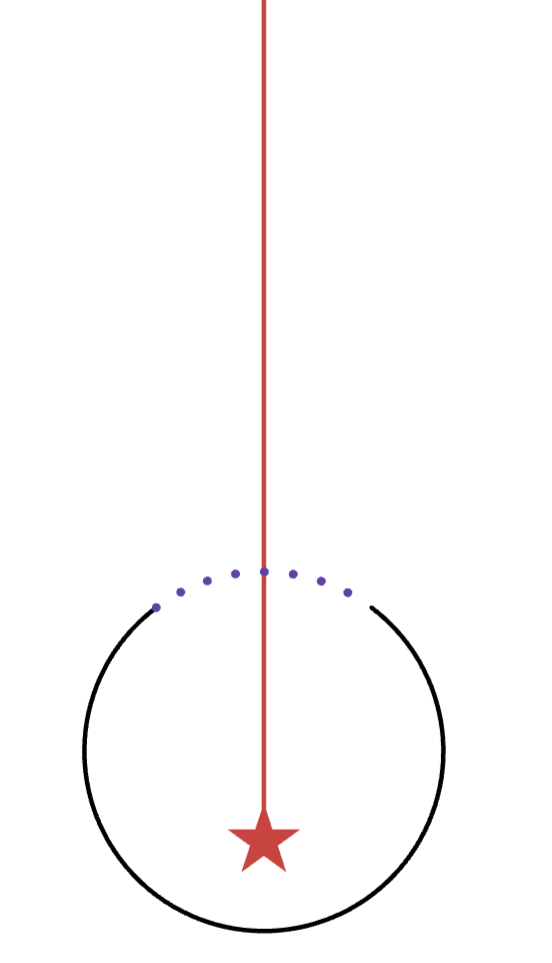}
  \includegraphics[width=0.32\linewidth]{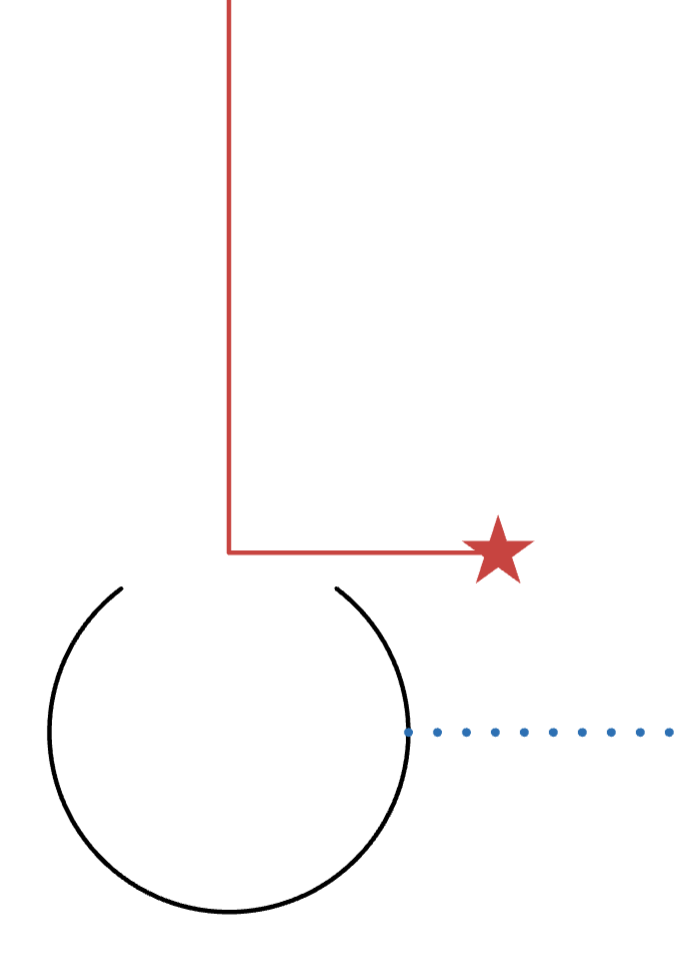}
  \caption{The original strategy. In the second image, the spy moves south and
    is trapped by the dotted purple walls. In the third, the spy moves east and
    is trapped later on, with the strategy drawing different walls in blue.}
  \label{fig:original-strategy}
\end{figure}

\begin{figure}[H]
  \centering
  \includegraphics[width=0.3\linewidth]{spy_pics/spy7a.png}
  \includegraphics[width=0.26\linewidth]{spy_pics/spy7b.png}
  \includegraphics[width=0.35\linewidth]{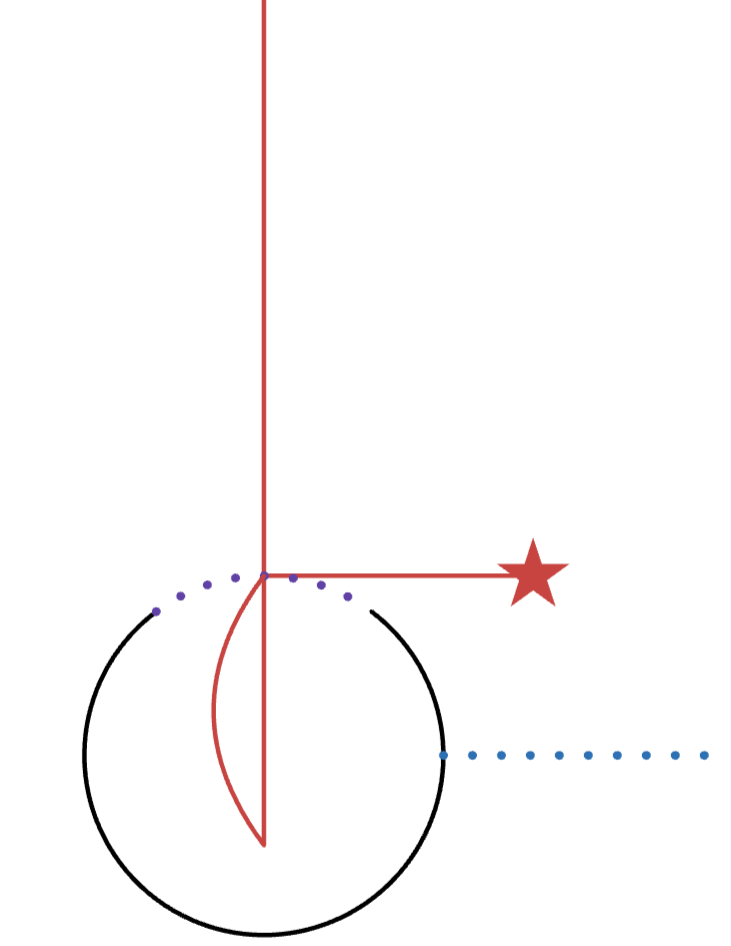}
  \caption{The Nice strategy. In the second image, the spy moves south and would
    be trapped by the dotted purple walls, were the strategy not Nice. In the
    third, the spy has moved back up and across the gap in the wall left by his
    path before continuing east, at which point the strategy from the third
    image of Figure~\ref{fig:original-strategy} is applied. The situation is
    strictly worse for the spy here than in that image, since looping back has
    cost him time and so allowed us to build strictly more walls.}
  \label{fig:nice-strategy}
\end{figure}
\end{proof}

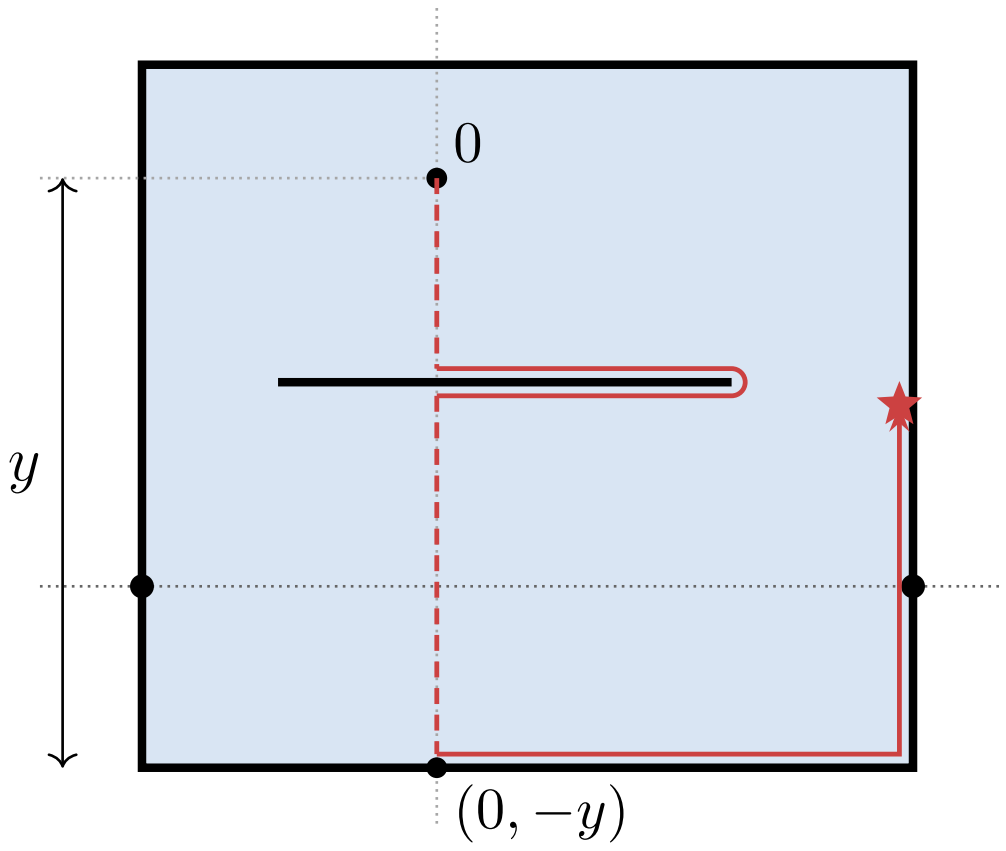
\begin{figure}[H]
  \centering
  \begin{tikzpicture}[scale=1.5]
    \fill[spyblue!45] (-1.3,0.5) rectangle (2.1,-2.6);
    \draw[guide] (0,0.75) -- (0,-2.85);
    \draw[wall] (-1.3,0.5) rectangle (2.1,-2.6);
    \draw[wall] (-0.7,-0.9) -- (1.3,-0.9);
    \draw[guide, black!60] (-1.75,-1.8) -- (2.5,-1.8);
    \fill (-1.3,-1.8) circle (1.5pt); \fill (2.1,-1.8) circle (1.5pt);
    \draw[<->, line width=0.5pt] (-1.65,0) -- node[left] {$y$} (-1.65,-2.6);
    \draw[guide] (-1.75,0) -- (0,0);
    \fill (0,0) circle (1.3pt) node[above right=-1pt] {\small $0$};
    \draw[spypath, densely dashed] (0,0) -- (0,-0.84);
    \draw[spypath] (0,-0.84) -- (1.3,-0.84) arc (90:-90:0.06) -- (0,-0.96);
    \draw[spypath, densely dashed] (0,-0.96) -- (0,-2.54);
    \draw[spypath, -{Stealth[length=5pt]}] (0,-2.54) -- (2.04,-2.54) -- (2.04,-1.0);
    \node[spy] at (2.04,-1.0) {};
    \fill (0,-2.6) circle (1.3pt) node[below right=-1pt] {\small $(0,-y)$};
  \end{tikzpicture}
  \caption{Theorem~\ref{thm:spy-lower-bound}. The spy runs south from the origin (dashed). When he meets a wall he runs along it, here around the end of the first wall and back to the $y$-axis just below it, until he reaches a point of the $y$-axis lower than any before; then he runs south again. Suppose he is contained after reaching $(0,-y)$. Every horizontal line between heights $0$ and $-y$ meets the boundary of the containing region at least twice, so its perimeter is at least $2y$ (Lemma~\ref{lma:southwards-bound}). The solid red parts of his path, of total length $L$, run along sides of walls other than the outer side of that boundary. So the walls total at least $y+L/2$, while he has run for time at most $y+L$.}
  \label{fig:lower-bound}
\end{figure}

Now consider the following strategy for the spy. He starts at the origin and
runs due south. If he meets a wall, he runs along it until either he reaches a
point of the $y$-axis lower than any he has visited so far (at which point he
resumes running due south) or he is contained. If the wall he is following
meets his own earlier path, he crosses the wall at that point and continues
along its other side. This is similar to the behaviour of the canonical vine
from our previous work on the related blob problem~\cite{blob}. Figure~\ref{fig:lower-bound} shows an example.

\begin{lemma}[Path requirements]
\label{lma:path-requirements}
If the spy is contained, then his path consists entirely of running south and
running along walls.
\end{lemma}
\begin{proof}
Immediate from the definition of his strategy.
\end{proof}

\begin{lemma}[Unique southward movement]
\label{lma:unique-south}
The spy never runs south along the same section of the $y$-axis twice, except
while running along a wall.
\end{lemma}
\begin{proof}
By the definition of his strategy, the spy runs south only along segments of
the $y$-axis lying below every point where he has previously run south.
Therefore he cannot do so twice on the same section of the $y$-axis.
\end{proof}

\begin{lemma}[Unique walls]
\label{lma:unique-walls}
Unless he is contained, the spy never runs along the same wall twice.
\end{lemma}
\begin{proof}
If the spy runs along the same wall twice, then he must have run in a loop. If
he ran only along walls during the loop, then he has made a loop along the
inside of a wall, and is thus contained. If instead he ran along the outside of
a wall, and so would in principle not be contained, then he must have been on
the $y$-axis at some point, at which point he would have run south. Indeed, the
spy can arrive on a piece of wall only if that wall is on the $y$-axis (in
which case the $y$-axis below that point is free), or if another piece of wall
brought him there (in which case his loop would be larger, and would contain a
point of the $y$-axis).

If the spy did not run only along walls, then by
Lemma~\ref{lma:path-requirements} he must have run down the $y$-axis during the
loop. That means he has run down the same part of the $y$-axis twice, which is
impossible by Lemma~\ref{lma:unique-south}.
\end{proof}

\begin{lemma}[Southward bound]
\label{lma:southwards-bound}
If the spy is contained after reaching the point $(0,-y)$, then the exterior
perimeter of the containing region has length at least $2y$.
\end{lemma}
\begin{proof}
Any closed region containing a continuous internal path from the origin to
$(0,-y)$ has height at least $y$, and its boundary meets every horizontal line
between heights $0$ and $-y$ in at least two points. Therefore its exterior
perimeter has length at least $2y$.
\end{proof}

\begin{lemma}[Time bound]
\label{lma:time-bound}
If the spy is contained after reaching the point $(0,-y)$, having run along a
total length $L$ of walls, then he is contained after running for time at most
$y+L$.
\end{lemma}
\begin{proof}
Since the spy runs along walls at unit speed, he has spent time $L$ running
along walls; by Lemma~\ref{lma:unique-walls} he never runs along the same wall
twice before he is contained, so no wall is counted twice. Similarly, by
Lemma~\ref{lma:unique-south}, he has spent at most time $y$ running south.
Therefore the spy has run for time at most $y+L$, and so he is contained within
that time.
\end{proof}

\begin{lemma}[Wall bound]
\label{lma:wall-bound}
If the spy is contained after reaching the point $(0,-y)$, having run along a
total length $L$ of walls, then the total length of wall is at least $y+L/2$.
\end{lemma}
\begin{proof}
By Lemma~\ref{lma:southwards-bound}, the containing region has exterior
perimeter at least $2y$. The spy can never have run along the outer side of
this perimeter, since otherwise he would have a path to the outside of the
region and would not be contained. Moreover, by Lemma~\ref{lma:unique-walls},
the spy runs along distinct walls, so the wall sides he has run along have
total length at least $L$. Therefore the sides never run along have total
length at least $2y$, and the sides run along have total length at least $L$.
Since each wall has two sides, the total length of wall is at least
$(2y+L)/2=y+L/2$.
\end{proof}

\begin{theorem}[Lower bound for the spy]
\label{thm:spy-lower-bound}
If the spy is contained after reaching the point $(0,-y)$, having run along a
total length $L$ of walls, then $\lambda>\frac12$.
\end{theorem}
\begin{proof}
By Lemma~\ref{lma:time-bound}, the time of containment is at most $y+L$. By
Lemma~\ref{lma:wall-bound}, at the time of containment the walls have total
length at least $y+L/2$. Therefore
\[
\lambda\ \ge\ \frac{y+L/2}{y+L}\ \ge\ \frac12,
\]
where the last inequality is equivalent to $y\ge0$. Moreover, since no wall has
been built at time~$0$, the spy runs south for a positive time before he first
meets a wall, so $y>0$ and the last inequality is strict.
\end{proof}

As the lower bound and the upper bound meet, the problem is now solved: the spy can be contained with probability one for every \(\lambda>1/2\), and he cannot be contained with probability one for any \(\lambda\leq 1/2\).

\section{Finite expected time}
\label{sec:finite-expected}

The lower bound of Theorem~\ref{thm:spy-lower-bound} also applies to the
stronger question of whether we can contain the spy in finite expected time,
since capture in finite expected time implies capture with probability one. It
is therefore also the first non-trivial lower bound for this question. More
surprisingly, perhaps, it is the first non-trivial bound of any kind for it.
The best upper bound is $2$, inherited from the blob
problem~\cite{bressan2007,blob}: a strategy that contains the blob (which one
may think of as uncountably many spies, running everywhere at once) catches the
spy surely, in bounded time.

We do, however, have some constraints on the strategies that could do better.
Any strategy that guarantees capture of the spy by some finite time $T$,
whatever he does, must contain the blob as well, since the blob may be viewed
as the set of all possible paths of the spy. It seems unlikely that the best
strategies against the spy are the deterministic ones that best contain the
blob.

Any strategy that beats the blob's bounds must therefore be randomized. It must
then consist of an infinite sequence of \emph{potential containments}, that is,
times at which there is a probability bounded below away from zero that the spy is captured.
If the goal is capture with probability one, a single such containment
suffices, since we may repeat it forever (Lemma~\ref{lma:prob-capture}). This
is not the case for finite expected time.

We call the period between consecutive potential containments a \emph{hunt}:
the $i$th hunt runs from the $(i-1)$st potential containment (or from time
$0$, for the first hunt) to the $i$th. If hunt $i$ lasts time $t_i$ and
succeeds with probability $p_i>0$, then the expected time of capture is
\[\sum_{n=1}^\infty\Bigl(\sum_{j=1}^nt_j\Bigr)\Bigl(\prod_{j=1}^{n-1}(1-p_j)\Bigr)p_n.\]
This need not be finite. Suppose that a hunt succeeds with probability $1/2$
and takes time $1$, and that if it fails we reset the spy using
Lemma~\ref{lma:resetting} so that he is again within the unit disk (which
multiplies the time scale by $2$), and try again. Then $p_i=1/2$ and
$t_i=2^{i-1}$, and the expected time is
\[\sum_{n=1}^\infty\bigl(2^n-1\bigr)2^{-n}=\sum_{n=1}^\infty\bigl(1-2^{-n}\bigr)=\infty,\]
since the terms tend to $1$.

More generally, we call a strategy a \emph{regular hunt} if each hunt, started
with the spy within the unit disk, takes time $t$ and succeeds with probability
$p>0$, and after each failure the game is reset (Lemma~\ref{lma:resetting}) so
that the spy is again within the unit disk. After a failed hunt the spy is
within distance $1+t$ of the origin, so each reset multiplies the time scale by
$1+t$; hence $t_i=t(1+t)^{i-1}$ and $p_i=p$. Since
$\sum_{j=1}^nt(1+t)^{j-1}=(1+t)^n-1$, the expected time is
\[\sum_{n=1}^\infty\bigl((1+t)^n-1\bigr)(1-p)^{n-1}p.\]
The $n$th term equals
\[\frac{p}{1-p}\bigl((1+t)(1-p)\bigr)^n-(1-p)^{n-1}p.\]
If $(1+t)(1-p)<1$, the series is dominated by a convergent geometric series and
so converges. If $(1+t)(1-p)\ge1$, its terms do not tend to $0$, and it
diverges. Since
\[(1+t)(1-p)<1\iff 1+t<\frac{1}{1-p}\iff t<\frac{1}{1-p}-1=\frac{p}{1-p},\]
a hunt that succeeds with probability $p$ yields a regular hunt strategy that
contains the spy in finite expected time if and only if $t<p/(1-p)$.

Therefore, starting from the unit disk, if there is a strategy that captures
the spy with probability $p$ within time less than $p/(1-p)$, then there is a
strategy that captures him in finite expected time. If such a strategy exists
with $\lambda\le2$, it would improve the upper bound. So far, no such strategy
has been found, and the upper bound remains $2$.

\section{AI Use}

The author acknowledges the use of Claude Opus 5.5 in order to verify calculations, check for typos and mistakes, and improve figure quality. All ideas and methods present in the paper are entirely the result of human effort.

\end{document}